\documentclass[11pt]{amsart}
\usepackage{amssymb,mathtools,array}
\newcolumntype{P}[1]{>{\raggedright\arraybackslash}p{#1}}
\usepackage[no-math]{fontspec}
\usepackage[hidelinks]{hyperref}
\usepackage{tikz}

\newtheorem{theorem}{Theorem}
\newtheorem{proposition}[theorem]{Proposition}

\newtheorem{corollary}[theorem]{Corollary}

\theoremstyle{definition}

\theoremstyle{remark}
\newtheorem{remark}[theorem]{Remark}

\newcommand{\F}[2]{\langle #1,#2\rangle_{F}}
\newcommand{\lean}[1]{{\ttfamily\def\_{\textunderscore\allowbreak}\def\.{.\allowbreak}#1}}
\newcommand{\crh}[1]{\lean{condensed-rh:\allowbreak #1}}
\newcommand{\hrh}[1]{\lean{hook-rh:\allowbreak #1}}
\newcommand{\ml}[1]{\lean{mathlib:\allowbreak #1}}
\newcommand{\tc}[1]{\lean{tauceti:\allowbreak #1}}
\newcommand{\core}[1]{\lean{lean:\allowbreak #1}}
\DeclareMathOperator{\sgn}{sgn}
\title[Normalizations and recursions in the Lean proof of GRH]{Normalizations and recursions in the
Lean proof of GRH}
\author{Paul-Olivier Dehaye}
\address{Université de Genève}
\email{paul-olivier.dehaye@unige.ch}
\address{hestia.ai}
\address{personaldata.io}
\address{Data Foundation (\url{http://data.foundation})}
\author{Marcel Fröhlich}
\email{mail@marcel-froehlich.de}
\date{\today}

\begin{document}

\begin{abstract}
In previous studies on the moment conjectures of the Riemann zeta function, the following has been
observed: these conjectures take a simpler form when the Hardy phase is used, which corresponds to a
normalization at the infinite places respectful of a global norm equal to $1$; and lower order terms of
the moments can be obtained through Giambelli identities, which provide more elegant computational
interfaces for interleaving factors at infinite and finite places. The Giambelli identities rest on a
type of recursion on partitions, by Durfee rank and by arms and legs rather than by rows and columns, which
keeps the symmetry with respect to the diagonal.

Aided by Lean, we explore how some of the most mysterious parts of the proof of the generalized Riemann
hypothesis for Dirichlet $L$-functions formalized in \texttt{leanprover-community/riemann-hypothesis}
can be rewritten in a condensed form respecting those symmetries, both in the normalization across
places and in the type of recursion, and with a more precise accounting of some of the bounds involved.
The results are partial and preliminary.

We hope this will shed some light on the structure of the proof. Our main goal is also to initiate a
conversation with the mathematical community on tools that support the mathematical exploration of
proof structures, at a time when formal proofs, many of them produced with AI assistance, are becoming
abundant. A (currently partial) formalization
of the results is available at \url{https://github.com/DataDotFoundation/Hook-RH/}.
\end{abstract}

\maketitle

\section{Introduction}\label{sec:intro}

The Lean formalization of the generalized Riemann hypothesis for Dirichlet $L$-functions, in the
condensed version pinned below, is long, and several of its steps are hard to see through: the
normalizations of the auxiliary forms, the local factors that enter the Gram determinant of its lower
bound, and the constants that it only bounds. We propose to read some of these parts through two layers
of normalization, and we rewrite a few of them accordingly. We do not attempt a full rewrite of the proof,
nor do we claim to improve it: its conclusion does not change.

Our aim is as much methodological as mathematical. Formal proofs of major results, many of them produced
with the help of AI systems, are becoming abundant, and they are large: the condensed proof studied here
has some 800 files and half a million lines of Lean. Checking such a proof is now routine; understanding
it is not. We would like to initiate a conversation with the mathematical community on the tools that
could support the exploration of the structure of such proofs: stable references to their declarations,
private rebuilds in which one hypothesis is changed at a time, decision procedures for their size
conditions, and ways to see which symmetries a proof respects and which it breaks. The experiments of
this note are small examples of what such tools allow, and Section~\ref{sec:recursion} ends with a list of
requests. A complementary approach, a historical census of the earlier mathematics that the original
formalization reuses, with links from its Lean declarations to dated sources, is that of
Askianakis \cite{As}; it reaches a similar conclusion, that the junctions where arguments must hold on
a common auxiliary object, and the sharpening of estimates, are where mathematicians can contribute.

The first layer is mathematical: how the places are normalized, and in particular how the archimedean
places are put on the same footing as the finite ones. The second is computational: how the arguments
recurse, by rows and columns or by the Durfee rank and the arms and legs of partitions, and how the
libraries of Lean have fixed these choices. Section~\ref{sec:layers} describes the two layers. Both are
suggested by earlier work on the moment conjectures for the Riemann zeta function, recalled in
Section~\ref{sec:rmt}: the Hardy phase, which is one half of Tate's self-dual normalization, makes the
conjectures simpler; and the Giambelli identities, which recurse on the Durfee rank, remove the hard
wall of the random-matrix model and organize the lower order terms, so that factors at the infinite and
at the finite places can be interleaved. Section~\ref{sec:rewrite} rewrites, in the light of these
insights and with Lean, some of the parts of the condensed proof where they apply: the skeleton of the lower
bound place by place, with an exact formula for the ratio of chain determinants; the local factors at
the infinite places (hook numbers) and at the finite places (Schur classes in the Hall algebra), both
with Giambelli expressions; the places where the proof removes the lower order terms; and a more precise
accounting of some of its bounds, in which, in preliminary experiments, the exponent $999$ of its size
conditions can be replaced by $54$, the hierarchy $x^{1000}\le x_1$ by $x^{290}\le x_1$, and the gap $r^8$
between the weights of the lifts by $r^6m^9$. Section~\ref{sec:further} describes further work, in particular a third
type of recursion, by ribbons of a fixed length, which appears on both sides of the proof.

A statement followed by an anchor \hrh{$\langle$name$\rangle$} is formalized as that declaration, with
the standard axioms only; ``exact arithmetic'' means
checked by computer on small cases. The appendices contain the conventions of the formalization
(Appendix~\ref{app:places}), the proofs of the Fock hook identity and of the Giambelli identity in the
Hall algebra (Appendices~\ref{app:fock} and~\ref{app:finite}), further pieces of the skeleton
(Appendix~\ref{app:skeleton}), and the status of each quantity (Appendix~\ref{app:status}).

\subsection*{Referring to declarations}
We write \crh{$\langle$name$\rangle$} for the declaration $\langle$name$\rangle$, fully qualified, in the
pinned version of the condensed RH proof: the repository \nolinkurl{leanprover-community/riemann-hypothesis},
which since November 2026 holds a highly condensed version of the original formalization of Alpöge and
Claude, based on the readable edition of Sernau \cite{Se}, at commit
\texttt{c5a6c91}. For example \crh{New.Rows.hookNumberMinus\_le} is the bound
$\mathrm{hk}(\mu^-_j)\le e^{x^{999}}$, and a path such as
\crh{src\slash{}New\slash{}OneLift\slash{}ComparisonOperator\slash{}GluingMaps.lean} refers to a file. For declarations that appear
only here we propose the same form with the name of the accompanying repository,
\hrh{$\langle$name$\rangle$}, for instance \hrh{HookRH.ExactBoxes.boxes\_colsMinus\_eq}, and for the
dependencies \ml{$\langle$name$\rangle$}, \tc{$\langle$name$\rangle$} and \core{$\langle$name$\rangle$}
for Mathlib, TauCeti and the Lean core library, at the versions pinned by Hook-RH. Each prefix stands for
a repository at a fixed commit; when the commit has to be explicit we write it after the prefix,
\lean{condensed-rh@c5a6c91:$\langle$name$\rangle$}, and a version of this paper is meant to be read
against one commit of Hook-RH, recorded with it. A reference of this form names a declaration in a
fixed snapshot, can be resolved by a reader or by a tool without searching, and survives later renamings
in the libraries; the qualified name also says which of the two proofs, the condensed one or ours, a
statement belongs to. Tactics and keywords of Lean are written plainly, as \lean{simp} or
\lean{termination\_by}.

\section{Two layers of normalization}\label{sec:layers}

A normalization is a choice that does not change the mathematics but changes what is visible. We
distinguish two layers. The mathematical layer fixes the local data at each place, measures, absolute
values and local factors, and decides whether the places are treated alike. The computational layer
fixes how arguments recurse and how objects are encoded, and in a formal library it decides which
statements are definitions and which are theorems. In both layers a convenient choice can break a
symmetry, which then has to be recovered through theorems.

\subsection{The mathematical layer: across places}\label{sec:norm}

\subsubsection*{Tate's normalization}
Tate's thesis fixes the local measures by self-duality \cite{Ta}. At a complex place the measure is
$2\,dx\,dy$, self-dual for the character $e^{-2\pi i\,\mathrm{Tr}(zw)}$, and the Gaussian
$e^{-2\pi|z|^2}$ is its own Fourier transform; $d\mu_T=e^{-2\pi|z|^2}\,2\,dx\,dy$ is a probability
measure, with moments $\int|z|^{2a}d\mu_T=a!/(2\pi)^a=\zeta_{\mathbb C}(a+1)$, where
$\zeta_{\mathbb C}(s)=(2\pi)^{1-s}\Gamma(s)$ is Tate's local zeta integral of this Gaussian. At a finite
place $w$ with residue field $\mathbb F_q$ the self-dual measure gives $\mathcal O_w$ volume $1$, so
$\mathrm{vol}\,GL_n(\mathcal O_w)=(q^{-1};q^{-1})_n$, and the local factors are power series in $q^{-1}$.
In the spirit of Tate's thesis, every place is treated by the same local recipe, global objects are
products of local ones, and what is genuinely global is isolated in constraints of product one.

\subsubsection*{Tate and Hardy}
For the Riemann zeta function, Hardy's function $Z(t)=e^{i\theta(t)}\zeta(\tfrac12+it)$ is real on the
critical line, and the moment conjectures take a simpler form for $Z$ (Section~\ref{sec:rmt}). Hardy's
normalization and Tate's are two halves of one self-duality. Write $\zeta(s)=\chi(s)\zeta(1-s)$. In Tate's
normalization, with the self-dual measure $dx$ for the character $e^{2\pi ix}$ and the Gaussian
$e^{-\pi x^2}$, $\chi$ is exactly the local $\gamma$-factor at the real place,
$\gamma_{\mathbb R}(s)=\zeta_{\mathbb R}(1-s)/\zeta_{\mathbb R}(s)$ with $\zeta_{\mathbb R}(s)=\pi^{-s/2}\Gamma(s/2)$
and root number $1$; for $\zeta$ the finite places contribute $\gamma$-factor $1$. Hardy's phase is then
\[
e^{i\theta(t)}=\gamma_{\mathbb R}(\tfrac12+it)^{-1/2},
\]
the square root of Tate's archimedean $\gamma$-factor on the critical line. Tate fixes the moduli
(measures, local factors, product one); Hardy takes the leftover unimodular part,
$|\gamma_{\mathbb R}(\frac12+it)|=1$, and splits it symmetrically so that $Z$ is real. Both express one
global constraint of norm one, Tate in the absolute values and Hardy in the phase. The parallel extends
to what each normalization is invisible to. Hardy's phase does not change $|\zeta|$, so the moments of
$|\zeta|$ are unchanged, but it changes derivatives, which is why the joint moments of $Z$ and $Z'$ are
simpler than those of $\zeta$ and $\zeta'$. Tate's normalization differs from that of the formalization
by characters of the degree such as $(2\pi)^{-\deg P}$, which cancel in every quantity centred across the
places, but it changes the individual local terms, into the form $\zeta_{\mathbb C}(a+1)=a!/(2\pi)^a$ in
which the same pattern appears at every place. Only the Tate half carries over to the GRH proof: every
quantity it bounds is a Gram determinant or a squared absolute value, blind to phases, and a
transcendental phase such as $e^{i\theta(t)}$ would break its $\ell$-adic height bounds. What carries
over from Hardy is the constraint of norm one, and the choice of normalizations in which the local
pieces look the same at every place.

\subsubsection*{The normalization in the formalization}
The formalization uses the normalization in which the algebra is exact: the Fischer pairing, which is
the Gaussian $\pi^{-1}e^{-|z|^2}dx\,dy$ with moments $a!$, and at the finite places the specialization
$\psi_n(f)=f(1_n)/(q;q)_n$ in base $q$. The two differ by characters of the degree,
$\int|P|^2d\mu_T=(2\pi)^{-\deg P}\F{P}{P}$ for homogeneous $P$ and $\psi^T_n=(-q)^n\psi_n$, so quantities
of product one, centred across the places, are the same in both; the second also exchanges the roles of
$h_n$ and $e_n$, so that at the finite places Tate's normalization transposes the diagrams. The archimedean
constants of Tate's normalization (the mass, the moments $\zeta_{\mathbb C}(a+1)$, the local zeta
integral $(2\pi)^{1-s}\Gamma(s)$ and the monomial moments $\alpha!/(2\pi)^{|\alpha|}$) are formalized with
Mathlib's Lebesgue measure on $\mathbb C$ (\hrh{HookRH\.TateGaussian\.tateGaussian\_moment\_eq\_zetaC}).

The formalization of the GRH proof fixes neither the measures nor this normalization of the places:
its Haar measures are Mathlib's \ml{MeasureTheory\.Measure\.haar}, normalized by an arbitrary compact set, so that the
constants of its constant terms are only known to be positive, and its heights (\tc{TauCeti\.PrimePadicIso\.HeightLe}) are
suprema over the conjugates rather than products over the places. Appendix~\ref{app:places} compares
these conventions with Tate's.

\begin{remark}[Inertia of the Lean conventions]
The conventions of Mathlib work against a symmetric treatment of the places, and the size of the library
and of the proof makes them costly to change. The clearest instance is the unit group
(\ml{NumberField\.Units}), although the part of the proof studied here does not use it. By the product
formula the units lie in the hyperplane $\sum_w\mathrm{mult}(w)\log w(x)=0$ of $\mathbb R^{\{w\mid\infty\}}$,
which is the symmetric home of the unit lattice and is the centring below. Mathlib
instead projects to the coordinate space $\{w\ne w_0\}\to\mathbb R$ (\ml{NumberField\.Units\.dirichletUnitTheorem\.logSpace}), dropping a
distinguished place $w_0$, chosen arbitrarily by \core{Nonempty\.some}, and
defines the regulator as the covolume of the unit lattice there (\ml{NumberField\.Units\.regulator}). The symmetric form
comes back only through \ml{NumberField\.Units\.finrank\_mul\_regulator\_eq\_det}, which restores the missing place by
adding the column $(\mathrm{mult}(w))_w$, the direction of the common scale, at the cost of a factor
$[K:\mathbb Q]$. The GRH formalization uses exactly this lemma in another part of the proof, for the
nonvanishing of the $S$-regulator in its Selmer levels (\crh{src\slash{}Lib\slash{}ClassField\slash{}GreenbergWiles\slash{}SelmerLevels.lean}). Every lemma downstream
inherits the choice of $w_0$, so moving to the symmetric hyperplane would mean rebuilding the interface of
Dirichlet's unit theorem; we work around it, as we do for the measures, by stating the symmetric
versions alongside.
\end{remark}

\subsubsection*{Centring at the infinite places}
Tate's constraint is the product formula over all places, $\prod_v|x|_v=1$ for $x\in K^\times$, and the
ideles split as $J=J^1\times\mathbb R_{>0}$, norm-one ideles times a scale. The splitting needs a section
of the norm, and the usual one puts the scale at a single archimedean place, which is the asymmetric
choice of Mathlib's unit lattice. The symmetric section spreads the scale over the infinite places in
proportion to their local degrees $n_v=[K_v:\mathbb R]$. On logarithmic sizes $x=(x_v)_v$, one per
infinite place, it removes the common scale:
\[
\tilde x_v=x_v-\frac{n_v}{n}\sum_w x_w,\qquad \sum_v\tilde x_v=0,\qquad \prod_v e^{\tilde x_v}=1,
\qquad n=\sum_w n_w .
\]
The fields of the proof are CM, so every infinite place is complex, $n_v=2$, and the weights are all
$1/f$, $f$ the number of infinite places. The norm-one coordinates $e^{\tilde x_v}$ are unchanged by a
common translation $x_v\mapsto x_v+c$. This is the archimedean part of Tate's picture, not his product
formula: it is a theorem for units, whose finite absolute values are $1$, and a free choice for quantities
that live only at the infinite places, which are those of this subsection. Where the proof uses product
one across finite and infinite places together, it does so elsewhere: in the normalization of the target
forms by $c_B$, which moves budget between the archimedean and the $\ell$-adic places
(Appendix~\ref{app:skeleton}), and in the exact ratio of chain determinants, where the powers of
$\mathrm{Nm}\,Q$ produced at the finite places of the twist cancel, leaving only local Euler factors
(Section~\ref{sec:gram}). For the quantities of the auxiliary forms:
\begin{itemize}
\item the Fock space of all the infinite places is a product of identical one-place Fock spaces, and
the normalizing constant $\mathrm{hk}$ of the auxiliary forms is a product of local hook products
(Theorem~\ref{thm:main});
\item the archimedean scales of the adelic Fock model split as a common scale times relative scales of
product one, and for the fields of the GRH formalization the relative scales are all $1$, since every
embedding sends the purely imaginary element $\jmath=-1/\sqrt{-d}$ of the Weil data to $i/\sqrt d$;
\item the lift weights split into a mean, moved by the tower, and a centred part that is the same at
every stage, and the diagrams $\mu^-_j$ are the same staircase at every place (\hrh{HookRH\.Staircase\.colsMinus\_indep}), so the
determinant twist of the descent is a power of the one global character $\prod_w\det(\cdot_w)$.
\end{itemize}
What remains place-dependent is then visible as such: the weights of the characters at the infinite
places.

\subsubsection*{What the normalization does and does not do}
It does not improve the arithmetic estimates: product one is free for algebraic numbers, rescalings
that do not depend on the twist cancel in the ratios the proof uses, and every quantity bounded is a
Gram determinant or a squared absolute value, blind to unit-modulus phases (see \emph{Tate and Hardy}
above). What the normalization can do is to make part of the
structure of the proof more visible: which quantities are local, which are global, and which local factors
are the same at every place.

\subsection{The computational layer: recursion}\label{sec:recursion}

\subsubsection*{Two recursions on partitions}
\begin{figure}[ht]
\centering
\begin{tikzpicture}[x=0.42cm,y=0.42cm,font=\scriptsize]
% rows
\begin{scope}
  \foreach \r/\l in {0/5,1/4,2/2,3/1} {
    \foreach \c in {1,...,\l} {\draw (\c-1,-\r) rectangle (\c,-\r-1);}
    \node[anchor=west] at (5.2,-\r-0.5) {$\l$};}
  \node at (2.5,-5.2) {rows $(5,4,2,1)$};
\end{scope}
% columns
\begin{scope}[shift={(7.5,0)}]
  \foreach \r/\l in {0/5,1/4,2/2,3/1} {\foreach \c in {1,...,\l} {\draw (\c-1,-\r) rectangle (\c,-\r-1);}}
  \foreach \c/\h in {0/4,1/3,2/2,3/2,4/1} {\node at (\c+0.5,-4.5) {$\h$};}
  \node at (2.5,-5.2) {columns $(4,3,2,2,1)$};
  \node at (2.5,-6) {$\kappa(1),\dots,\kappa(4)=1,2,1,1$};
\end{scope}
% Frobenius coordinates
\begin{scope}[shift={(15,0)}]
  \foreach \c in {1,...,4} {\fill[blue!25] (\c,0) rectangle (\c+1,-1);}
  \foreach \c in {2,...,3} {\fill[blue!25] (\c,-1) rectangle (\c+1,-2);}
  \foreach \r in {1,...,3} {\fill[red!25] (0,-\r) rectangle (1,-\r-1);}
  \fill[red!25] (1,-2) rectangle (2,-3);
  \fill[gray!45] (0,0) rectangle (1,-1); \fill[gray!45] (1,-1) rectangle (2,-2);
  \foreach \r/\l in {0/5,1/4,2/2,3/1} {\foreach \c in {1,...,\l} {\draw (\c-1,-\r) rectangle (\c,-\r-1);}}
  \node at (2.5,-5.2) {$(a\mid b)=(4,2\mid 3,1)$};
  \node at (2.5,-6) {arms {\color{blue!70!black}$a_i$}, legs {\color{red!70!black}$b_i$}};
\end{scope}
% Durfee square
\begin{scope}[shift={(22.5,0)}]
  \fill[gray!45] (0,0) rectangle (2,-2);
  \foreach \r/\l in {0/5,1/4,2/2,3/1} {\foreach \c in {1,...,\l} {\draw (\c-1,-\r) rectangle (\c,-\r-1);}}
  \draw[very thick] (0,0) rectangle (2,-2);
  \node at (2.5,-5.2) {Durfee rank $d=2$};
  \node at (2.5,-6) {$|\lambda|=12$};
\end{scope}
\end{tikzpicture}
\caption{The partition $\lambda=(5,4,2,1)$, specified in four ways. By its rows, the encoding of
Mathlib (\ml{YoungDiagram\.equivListRowLens}); by its columns, the transposed partition, or by the
numbers $\kappa(h)$ of columns of each height $h$, the encoding of the condensed proof
(\crh{New\.DescentPair\.colsMinus}); by its Frobenius coordinates, the arms $a_i=\lambda_i-i-1$ and
legs $b_i=\lambda'_i-i-1$ of the diagonal boxes (shaded); and by its Durfee rank $d$, the side of the
largest square in the diagram, with $|\lambda|=\sum_{i<d}(a_i+b_i+1)=8+4$. A recursion on rows strips the first row; a recursion on hooks strips the
outer hook $(a_1\mid b_1)=(4\mid3)$, leaving $(2\mid1)$, and commutes with transposition
(\hrh{HookRH\.Recursion\.frobenius\_conj}), which only
exchanges $a$ and $b$.}
\label{fig:partition}
\end{figure}
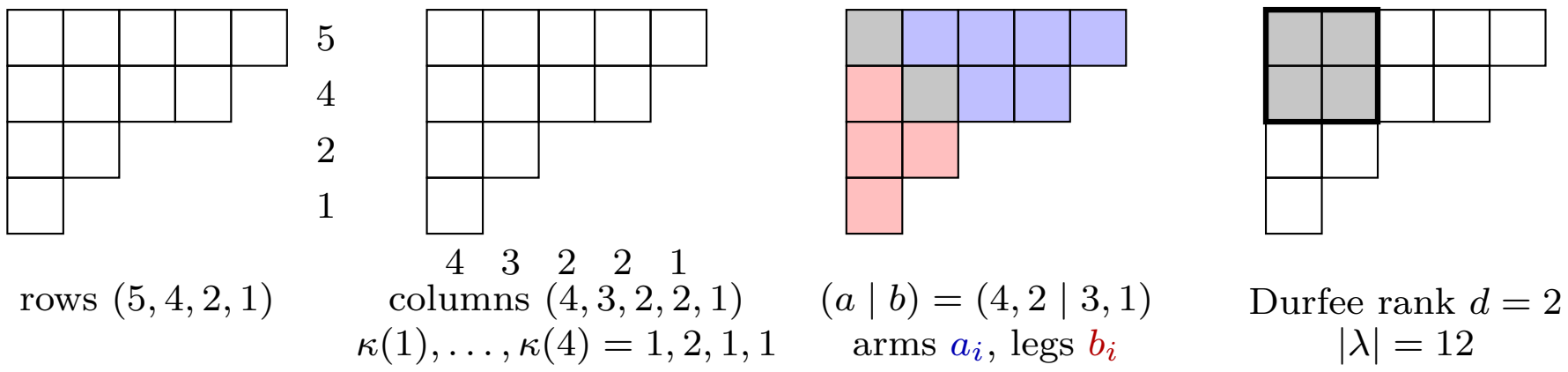

Most arguments about a partition $\lambda$ are recursions, and two kinds are natural
(Figure~\ref{fig:partition}). The first strips
a row (or a column): Jacobi--Trudi determinants, the row-length encoding of Young diagrams, the
branching $U(N-1)\subset U(N)$, and the proof of Theorem~\ref{thm:main} in the formalization
(\hrh{HookRH\.Fock\.fischer\_hwv\_eq\_hookProd}), by structural recursion on the number of rows and then on the
number of full columns. The second strips the outer hook $(a_1\mid b_1)$ and recurses on the diagram
inside it, decreasing the Durfee rank by one: Frobenius coordinates, the Giambelli formula, the Durfee
decomposition $H(\lambda)=\prod_{i,c<d}(s_i+t_c+1)\,H(\mu)H(\rho)$ (\hrh{HookRH\.hookProd\_eq\_durfee}), and the
bounds of Section~\ref{sec:bounds} by the Durfee rank and the first arm and leg
(\hrh{HookRH\.hookProd\_le\_durfee}). The two differ in what they preserve. Transposition $\lambda\mapsto\lambda'$
exchanges a recursion on rows with a recursion on columns, so a statement proved by rows must be
proved again, or transported, for columns; it fixes the Durfee rank and only exchanges arms and legs, so
a statement proved by peeling hooks is symmetric by construction. Both points are formalized for the
list encoding: the two recursions give the same number of boxes (\hrh{HookRH\.Recursion\.boxesFrob\_eq\_sum}),
and the Frobenius coordinates of the transposed partition are those of the partition with arms and legs
exchanged (\hrh{HookRH\.Recursion\.frobenius\_conj}), because removing the outer hook commutes with
transposition. The hard wall of Section~\ref{sec:rmt} is
the trace of a recursion on rows (at most $N$ of them); the $k\times k$ Giambelli determinant of the
$2k$-th moment, and the determinants of the size of the Frobenius rank for the lower order terms
\cite{DeL}, are the trace of a recursion on hooks. Durfee recursion also changes the cost: a Giambelli
determinant has size $d\le\sqrt{|\lambda|}$, against $\ell(\lambda)$ for Jacobi--Trudi.

\subsubsection*{Cauchy--Binet}
The determinantal identity that the condensed proof uses most is the Cauchy--Binet formula, as a sum over
strictly increasing sequences, $\det(AB)=\sum_I\det A_{\cdot,I}\det B_{I,\cdot}$
(\crh{New\.det\_mul\_eq\_sum\_increasing}): in the Weyl kernel, in the polarization of the forms, and,
with Hadamard's inequality, in the bound for the comparison operator. Each sequence $I$ is a column of the
diagram, and the column fillings that the proof counts (\crh{New\.ColumnFilling}) are one sequence per
column: in this form Cauchy--Binet is a recursion on columns, and transposition exchanges the two factors
rather than the rows and the columns of the partition. Its continuous form, the identity of Heine and
Andréief, turns averages over $U(N)$ into Toeplitz determinants of size $N$, and this is where the hard
wall of Section~\ref{sec:rmt} enters. Its infinite form is the expansion of a Fredholm determinant,
$\det(1+AB)=\sum_I\det A_{\cdot,I}\det B_{I,\cdot}$ over the finite sets $I$, and it becomes symmetric
with respect to the diagonal once partitions are indexed by their modified Frobenius coordinates
$\lambda_i-i+\frac12$, as in Okounkov's infinite wedge \cite{Ok}, where transposition is the exchange
of particles and holes. The formula of Borodin and Okounkov writes a Toeplitz determinant as such a
Fredholm determinant, from Gessel's expansion of Toeplitz determinants over partitions and the infinite
wedge \cite{BO}: the Cauchy--Binet counterpart of the recursion on hooks.

\subsubsection*{\texttt{termination\_by}}
In Lean the two recursions are of different kinds. Stripping the first row of a list of rows is
structural recursion, which the kernel evaluates. Peeling the outer hook produces the list of the
remaining rows shortened by one, which is not a sublist, so the definition needs a measure that
decreases, given by \lean{termination\_by}, and is compiled to well-founded recursion
(\hrh{HookRH\.Recursion\.frobenius}, in \hrh{HookRH\slash{}Layers\slash{}Recursion.lean}):
\begin{verbatim}
def frobenius : List Nat -> List (Nat x Nat)
  | [] => []
  | a :: rest =>
    if a = 0 then [] else
      let leg := (rest.filter (. > 0)).length
      let inner := (rest.map (. - 1)).filter (. > 0)
      (a - 1, leg) :: frobenius inner
termination_by l => l.length
\end{verbatim}
For $\lambda=(4,3,3,1)$ it returns the coordinates $(3,1,0\mid3,1,0)$. The measure could equally be the
number of boxes or the Durfee rank itself; the length of the list is the one for which the proof of
decrease is shortest. The choice has consequences. Definitions by well-founded recursion are
irreducible for the kernel: the number of boxes computed by rows, $11$, is checked by \lean{decide}, the
same number computed from the Frobenius coordinates is not, and has to be obtained from the equation
lemmas (\lean{simp}) or by the compiler (\lean{native\_decide}, which trusts the compiled code). Proofs
about it go through functional induction on the measure rather than through the inductive type.

The same separation appears in the core library. \core{Nat\.gcd} is defined by Euclid's algorithm with
\lean{termination\_by m}, as ``the logical model'', and is overridden by an arbitrary-precision
implementation both in the kernel and in the compiler (\lean{@[extern "lean\_nat\_gcd"]}). Other
algorithms (binary gcd, subtractive Euclid) are equally valid mathematically; one was chosen as the
definition, the others become theorems, and the efficient one is not a definition at all.

\subsubsection*{Conventions chosen by the libraries}
The same partition can be encoded by its rows or by its columns, and a library has to choose. Mathlib
chooses the rows. Its Young diagrams are drawn in English notation, their canonical encoding is the
list of row lengths (\ml{YoungDiagram\.equivListRowLens}), and its semistandard tableaux are weakly
increasing along the rows and strictly increasing down the columns
(\ml{SemistandardYoungTableau}); transposition is a separate order isomorphism
(\ml{YoungDiagram\.transposeOrderIso}). The GRH formalization chooses the opposite. Its diagrams are
encoded by the number of columns of each height (\crh{New\.DescentPair\.colsMinus}, $\kappa_\tau(h)$), its highest-weight
vectors are products of leading minors, one per column, and the basis tensors it counts are column
fillings, strictly increasing along the columns with no condition along the rows
(\crh{New\.ColumnFilling}); Hook-RH translates between the two by $\lambda_i=\sum_{i<h<N}\kappa(h)$
(\hrh{HookRH\.rowLen}). This is natural for the representation theory (a column of height $h$ is
$\Lambda^h$ of the standard representation, a minor), and it is why the proof's bound on column
fillings is $(t+1)^L$ rather than a dimension of a representation. At the finite places Tate's
normalization exchanges $h_n$ and $e_n$ and so transposes the diagrams (Section~\ref{sec:finite}):
a convention of normalization becomes a convention of encoding.

The Robinson--Schensted--Knuth correspondence is the standard example of an algorithm with several
equally valid forms. Its insertion can bump along rows or along columns, its tableaux can be drawn in
English or French notation, and its dual form (for $0$--$1$ matrices) exchanges the roles of rows and
columns \cite{Fu}. Symmetries such as the exchange of the two tableaux under inversion, or the effect of
transposition, are then theorems about the chosen form rather than features of the definition. RSK is
not formalized in Mathlib, in the GRH formalization or in TauCeti at the versions used here; whichever
form is chosen first will fix which of these symmetries come for free.

\subsubsection*{Trade-offs, and discovery}
From a computational standpoint the trade-offs are concrete. Structural recursion on rows evaluates in
the kernel, has the simplest induction principle, and matches the list encoding; recursion on hooks
needs a measure, does not reduce by \lean{decide}, and its induction principle is generated rather
than primitive, but it gives statements that are symmetric under transposition and determinants of size
the Durfee rank. The same pattern holds beyond partitions: Mathlib's unit lattice drops a place
(Section~\ref{sec:norm}), its Haar measures are normalized by an arbitrary compact set, its heights are
suprema over conjugates; in each case a simple definition breaks a symmetry that is then recovered
through theorems.

It is uncertain how these choices bias discovery, now that much of the search for proofs is done with
language models trained on the libraries. A model that has learned Mathlib will tend to recurse on rows,
to drop a place, and to carry unnormalized constants, because that is where the lemmas are; proofs that
need the other recursion or the symmetric normalization are longer to find, and may not be looked for.
Our own formalization followed the library: the Fock hook identity was proved by rows, and the Durfee
decomposition, the Giambelli form and the Durfee bounds came afterwards, when the question of symmetry
was asked. One valid goal is therefore to re-engineer the algorithms that combine analytic and
arithmetic arguments in the light of normalizations that treat all places alike: Tate's self-dual local
measures and product one; Arakelov's view of the archimedean places as fibres of an arithmetic
surface, in which a height such as the budget of \tc{TauCeti\.PrimePadicIso\.HeightLe} is an arithmetic degree \cite{Ar}; and
the condensed framework of Clausen and Scholze, which treats archimedean and non-archimedean analysis
in one language \cite{CS}. Whether a recursion that respects these symmetries is also the one that
computes best, or that a model finds first, is an open question, and the examples above suggest that
the answer depends as much on the mathematics as on the Lean libraries, which follow historical
preferences of mathematicians operating under Math 1.0\footnote{By ``Math 1.0'' we mean, as a
shorthand, mathematics as practised before the large-scale use of proof assistants and AI systems:
written and refereed by human specialists, one article at a time.}, i.e.\ under incentive structures towards
extreme specialization, that are very fast evolving.

\subsubsection*{A request for tools}
These observations suggest tools that the Lean ecosystem could provide to explore the symmetries that a
proof is missing. Mathlib already transports statements along one symmetry automatically: the attributes
\lean{@[to\_additive]} and \lean{@[to\_dual]} generate, from a lemma, its additive or order-dual
counterpart. The same mechanism could transport statements along transposition of partitions, along
the exchange of places, or along a change of normalization by a character of the degree, so that a
statement proved by rows comes with its version by columns and a statement at one place with its version
at all of them. A linter could flag definitions that break a symmetry the mathematics has, such as a
distinguished place chosen by \lean{Nonempty.some} or a Haar measure normalized by an arbitrary compact
set, and point to the symmetric variant when the library has one. For recursion, a tool could propose the
alternative measures for \lean{termination\_by} that a definition admits, report which of them the kernel
can evaluate, and generate the theorem relating two recursions that compute the same function. For bounds,
the search we did by hand for the exponents of \crh{New\.Data\.le\_of\_hasLogBound}, the least exponent
that each size condition needs, could be automated across a whole proof, so that the hierarchy of scales of a
formalized argument is computed rather than chosen. And search tools, increasingly used by language models,
could index statements up to these symmetries, so that a lemma stated by columns is found by a query stated
by rows. Such tools could help make the missing symmetries of a proof visible, and reduce the bias towards
the conventions that happen to be in the libraries. These are requests, not specifications: we raise them
to start a discussion, and expect that mathematicians, library maintainers and tool builders will see
better ways to meet the same needs.

\section{Insights from the random matrix conjectures}\label{sec:rmt}

\subsection*{The Hardy phase}
For the Riemann zeta function, the moment conjectures take their simplest
form once the phase is removed: Hardy's function $Z(t)=e^{i\theta(t)}\zeta(\tfrac12+it)$ is real on the
critical line. Its random-matrix model is the characteristic polynomial of a unitary matrix rotated in
the same way, so that it is real on the unit circle, and the same normalization simplifies the joint
moment conjectures for $Z$ and its derivative $Z'$: in the unitary model these joint moments reduce to
sums over partitions of explicit combinatorial weights, hook-type products, with Barnes $G$ values as
the normalizing factor \cite{De}. As Section~\ref{sec:norm} explains, the Hardy phase is the square
root of Tate's archimedean $\gamma$-factor on the critical line, the half of a self-dual normalization
that acts on phases. The insight is that a normalization that treats all the pieces alike, here the
archimedean factor and the functional equation, brings hidden combinatorial structure to the surface.

\subsection*{Giambelli identities}
In \cite{DeL} the lower order terms of the moment conjectures, in the
recipe of Conrey, Farmer, Keating, Rubinstein and Snaith, are computed with symmetric functions, and
the computation reduces to determinants of much smaller size than one would expect. Each term is
indexed by small partitions, the deviations from the shape that gives the leading term, and the
Giambelli formula computes it as a determinant whose size is set by those small partitions alone, the
Frobenius rank, not by the large shape; the leading term is the empty deviation. Behind it, though not
made fully explicit in \cite{DeL}, is a uniform view of the moment conjectures, lower order terms
included: a homogeneous description across the places, the archimedean factor treated like the local
factors at the primes, and an overall integral that matches the factors according to their total
weight. The Giambelli determinants are the interface at which the factors at the infinite and at the
finite places are interleaved.

\subsection*{The hard wall}
We read the Giambelli formula as what allows the symmetry across places to re-emerge. The random-matrix
conjectures are usually expressed as a limit $N\to\infty$ of averages over $U(N)$, expanded in Schur
functions $s_\lambda(x_1,\dots,x_N)$, which vanish as soon as $\lambda$ has more than $N$ rows: a hard
wall, which singles out the archimedean place, has no counterpart in the local factors at the primes,
and breaks the symmetry between the rows and the columns of the partitions. The $2k$-th moment itself is
a Schur function of a rectangle, $\mathbb E_{U(N)}|\Lambda_A(1)|^{2k}=s_{\langle N^k\rangle}(1^{2k})$
\cite{BG}, $k$ rows of length $N$; for $N\ge k$ its Durfee rank is $k$, so the Giambelli formula writes it as a
$k\times k$ determinant of hook Schur functions, in which $N$ enters only through the arm lengths and
arms and legs play symmetric parts. The wall disappears from the expression, the size of the
determinant is set by the moment rather than by the rank of the group, and the archimedean factor can
be matched with the local factors at the primes.

The same wall, and its removal, appear for Toeplitz minors. Bump and Diaconis extend Heine's identity to
minors, so that averages over $U(N)$ of $s_\lambda(g)\overline{s_\mu(g)}f(g)$ become Toeplitz determinants
of size $N$ with rows and columns shifted by $\lambda$ and $\mu$, and they compute the limit $N\to\infty$
with the representation theory of symmetric groups \cite{BD}; Tracy and Widom obtain the same limit from
the Wiener--Hopf factorization of the symbol \cite{TW}; and the identity between the two forms is a
differentiated version of the Jacobi--Trudi identity \cite{DeBDTW}. In the limit $N$ disappears and the
size is set by $\lambda$ and $\mu$, but the expression is organized by rows. A Giambelli form, of the size
of the Durfee ranks of $\lambda$ and $\mu$, would be the analogue for Toeplitz minors of what the
Giambelli formula does for the lower order terms below; the Fredholm expansion in Frobenius coordinates
of Section~\ref{sec:recursion} is a natural place to look for it.

\subsection*{Lower order terms in the moment conjectures}
The lower order terms benefit from the same expression \cite{DeL}. Their coefficients are sums, over
pairs $(\kappa,\lambda)$ of small partitions, of an arithmetic factor times the number of standard
tableaux of the $k\times k$ square with $\kappa$ and $\lambda$ removed at its two corners. These numbers
are Frobenius--Schur functions of the small partitions, evaluated at the Frobenius coordinates of the
square, and the Giambelli formula computes them as determinants whose size is the Frobenius rank of the
small partition, at most of order $\sqrt{|\lambda|}$. In this form they are visibly polynomial in $k$, of
degree at most twice the size of the small partition, which gives their continuation in $k$; and the
leading term is the empty pair, the full square, whose hook product $\prod_{i,j<k}(i+j+1)$ is the
Barnes $G$ ratio of the leading coefficient. Every lower order term is thus a small perturbation of the
same square, computed by a determinant set by the perturbation alone, with no reference to $N$. The same happens for the hook numbers of the GRH proof
(Corollary~\ref{cor:giambelli}, Section~\ref{sec:arch}): the Giambelli form has the size of the Durfee square, not of the number
of rows of the matrices.

\subsection*{The two layers}
The two insights fall into the two layers of Section~\ref{sec:layers}. The Hardy phase belongs to the
mathematical layer: it is the half of a self-dual normalization across places that acts on phases, and
the GRH proof, which bounds only absolute values, can use the other half, Tate's. The Giambelli formula
belongs to the computational layer: it is the recursion on the Durfee rank and on arms and legs, rather
than on rows, and it is this recursion that makes the expressions symmetric under transposition, small,
and free of the hard wall. Section~\ref{sec:rewrite} applies both to the condensed proof.

\section{A formalized rewrite of parts of the condensed proof}\label{sec:rewrite}

We now rewrite some of the parts of the condensed proof where the two insights apply, in Tate's
normalization and with Giambelli expressions where they exist, and with Lean. The selection is partial:
it follows the hook numbers and the local factors of the lower bound, and leaves most of the proof
untouched. Several of the statements below are formalized; others are checked in exact arithmetic or
remain open, as indicated.

\subsection{The skeleton of the lower bound, place by place}\label{sec:gram}
The lower bound of the GRH proof is a bound for one determinant: the Gram determinant of the lifts
$\Theta_\xi y_1,\dots,\Theta_\xi y_n$ of a family of target forms, for twists $\xi$ (the main
inequality, \crh{src\slash{}New\slash{}Reduction\slash{}MainInequality.lean}, bounds it from both sides). The formalization measures it in
two languages: by a \emph{covolume} at the archimedean places, for the untwisted lift $\Theta_1$, and by
an \emph{index} at the finite places, for a twist $\xi_\iota$ chosen at each prime. We present the
argument homogeneously over all places.

\subsubsection*{Places and local twists}
The places of $\mathbb C$ seen by the proof are the automorphisms $\sigma$ of $\mathbb C$ and the pairs
$\iota\mid\ell$ of a prime and an isomorphism $\mathbb C\simeq\overline{\mathbb Q}_\ell$, with absolute
values $|x|_\sigma=|\sigma x|$ and $|x|_\iota=|\iota x|_\ell$. At each place $v$ the proof uses a
\emph{local twist}: $\xi_\sigma=1$ and $\xi_\iota$ chosen at $\ell$. A local bound for the Gram determinant
is
\[
\bigl|\lambda_v\,\mathrm{Gram}(\xi_v)\bigr|_v\le e^{b_v},
\]
with a clearing factor $\lambda_v$ that is $1$ at the archimedean places and $|\gamma_\iota|^{2n'}$ at
$\iota$, for the denominators $\gamma_\iota$ of the $n'$ vectors that complete the family to a basis. The
covolume supplies the bounds at the archimedean places (with Hadamard's inequality for the completing
vectors), and the index those at the finite places.

\begin{proposition}[Product formula for the Gram determinant]\label{prop:gram}
Let the Gram determinant of a basis have local bounds $b_v$ at every place, with $b_\sigma\le c$ and
$\sum_\ell \sup_{\iota\mid\ell} b_\iota\le d$. Let the family $\lambda_\iota^{-1}$ have height at most
$b_{\mathrm{clear}}$ and the twist ratios $Z(1)/Z(\xi_\iota)$ height at most $b_{\mathrm{vol}}$, where
$Z(\xi)=\det(\Theta_\xi^*\Theta_\xi)$. Then $0\le c+d+b_{\mathrm{clear}}+b_{\mathrm{vol}}$.
\end{proposition}

This is the theorem ``a twist for each prime'' of the formalization
(\crh{New\.TwistedLattice\.covolume\_add\_index\_nonneg}), whose conclusion
$0\le c+2\delta+n'(b_{\mathrm{short}}+b_{\mathrm{denom}})+b_{\mathrm{vol}}$ follows from the proposition
and the two suppliers of local bounds (\hrh{HookRH\.GramPlaces\.covolume\_add\_index\_nonneg\_places}). The proof is the product formula: the archimedean bounds
control $\mathrm{Gram}(1)^{-1}$, the finite ones $\lambda_\iota\,\mathrm{Gram}(\xi_\iota)$, and their product
with $\lambda_\iota^{-1}$ and $Z(1)/Z(\xi_\iota)$ is $1$.

\subsubsection*{The same pattern for one lift}
The height of $Z(1)/Z(\xi_\iota)$ factors over the single lifts of the chain. For one lift the
formalization compares the Gram determinant with the determinant $\Delta(\vartheta)=\det(\mathrm{pr}\,U_\vartheta)$
of a comparison operator $U_\vartheta$, normalized by $\mathrm{hk}^2$, compressed to the lifts. It is
bounded in the same way: at the archimedean places at the trivial twist, at $\iota$ at the twist
$\xi_\iota^j$. Any number $\Delta(\xi)$ that depends on a twist and has local bounds $b_v$ at the local
twists has a ratio $\Delta(\xi_\iota)/\Delta(1)$ of height at most $\sum_v b_v$; both determinants of the
lower bound are instances. The hook number enters $U_\vartheta$ as the constant of a tight frame,
$\sum_a\langle f_a,\zeta\rangle f_a=\mathrm{hk}^2\zeta$. In the archimedean bound for $\Delta(1)$ it is
negligible: the bound $e^{3dA}$, $A=fmb\log^2 b$, is made of counts of classes and of denominators
(Section~\ref{sec:bounds}).

\subsubsection*{The whole ratio, exactly}
The formalization proves an exact identity for the ratio $Z(\vartheta)/Z(1)$ before bounding its height,
and its pieces assemble into one formula with no bound: with $d$ the number of target forms,
\[
\frac{Z(\vartheta)}{Z(1)}=\Bigl(\mathrm{Nm}\,Q^{e/2}\prod_{1\le i<j\le m}\rho_{ij}(\vartheta)\Bigr)^{d}
\prod_{j=1}^{m}c_Q(\vartheta^j,j)^{d}\,\frac{\det R_j(\vartheta^j)}{\det R_j(1)} .
\]
Here $\rho_{ij}(\vartheta)=\prod_{z=1}^{t}\bigl|L^{MQ}(z,(\nu\vartheta^{j-i})^{-1})/L^{M}(z,\nu^{-1})\bigr|$ is a
product of ratios of Hecke $L$-values, $\nu$ the quotient of the $j$-th and $i$-th lift characters (the
arithmetic factor); $c_Q=(\mathrm{Nm}\,Q)^{rt}\prod_{w\in Q}\prod_{i=t+1}^{t+r}(1-q_w^{-i})$ is a product of
local Euler factors at the places of the twist, and equals $1$ at the trivial twist; $R_j$ is the series
of Rallis' formula for the $j$-th lift, a spherical Hecke operator on the target forms; and $e$ is an
integer independent of $\vartheta$, which the formalization only shows to exist. Following the exponents
through its proofs, $e=-2rtm$, with $r$ the rank of $Y_0$, $t$ the rank step of the tower and $m$ the
number of lifts (\hrh{HookRH\.ExactE\.div\_chainDeterminant\_one\_eq}): the order of the block triangular groups gives the index of the last level the
exponent $-(rtm+t^2m(m-1)/2)$, and each of the $m(m-1)/2$ squares of the triangle of lifts has a
commutation constant and an adjoint constant of exponent $t^2$ each (for the adjoint constant,
$-g_ng_{n+1}-t(t+2g_n)+g_{n+1}g_{n+2}=t^2$ with $g_n=r+nt$, from two kernel reversals and a Gauss sum).
The power $(\mathrm{Nm}\,Q)^{ed/2}=(\mathrm{Nm}\,Q)^{-rtmd}$ then cancels the $m$ powers $(\mathrm{Nm}\,Q)^{rtd}$ in the
$c_Q$, and
\[
\frac{Z(\vartheta)}{Z(1)}=\Bigl(\prod_{1\le i<j\le m}\rho_{ij}(\vartheta)\Bigr)^{d}
\prod_{j=1}^{m}\Bigl(\prod_{w\in Q}\prod_{i=t+1}^{t+r}\zeta_w(i)^{-1}\Bigr)^{d}\frac{\det R_j(\vartheta^j)}{\det R_j(1)}
\]
(\hrh{HookRH\.ExactFinal\.chainDeterminant\_div\_one\_eq\_euler}): $L$-value ratios, local Euler factors in Tate's normalization, and Rallis determinants, with no
power of the norm of the modulus. The global norm-one normalization is exactly what makes the norm
powers disappear. The unknown positive constants of the formalization (normalizations of Haar measures,
the constant of the inner product formula) cancel in the ratio. This is the leading-term shape of the
moment conjectures, an arithmetic factor times local factors, without lower order terms, which the data
of the proof remove (Section~\ref{sec:lower}).

\subsection{Local factors at the infinite places: hook numbers}\label{sec:arch}
\subsubsection*{The object}
Let $\sigma$ be a set of variables. The \emph{Fischer} (Bargmann--Fock) pairing on
$\mathbb{Q}[x_v : v\in\sigma]$ is
\[
\F{p}{q}=\sum_{\alpha}\alpha!\,p_\alpha\,q_\alpha=p(\partial)\,q\big|_{0},\qquad \alpha!=\prod_v \alpha_v!.
\]
Let $\Phi$ be a finite set (the \emph{places}), $N\colon\Phi\to\mathbb{N}$, and
$\kappa\colon\Phi\times\mathbb{N}\to\mathbb{N}$. For each $\tau\in\Phi$ take an array of variables
$x_{(\tau,a),b}$ with rows $a<N_\tau$ and columns $b\in\mathbb{N}$, and let $\Delta_{\tau,h}$ be the
leading $h\times h$ minor of block $\tau$. The \emph{highest-weight polynomial} and the \emph{hook
number} are
\[
P_\kappa=\prod_{\tau\in\Phi}\ \prod_{h<N_\tau}\Delta_{\tau,h}^{\kappa_\tau(h)},\qquad
\mathrm{hk}(\kappa,N)=\F{P_\kappa}{P_\kappa}\in\mathbb{Z}_{>0}.
\]
The number $\kappa_\tau(h)$ counts the columns of height $h$ of a Young diagram $\lambda_\tau$, whose rows
are $\lambda_\tau(i)=\sum_{i<h<N_\tau}\kappa_\tau(h)$, and $P_\kappa$ is homogeneous of degree
$|\lambda|=\sum_\tau|\lambda_\tau|$, so that $\mathrm{hk}(\kappa,N)=(2\pi)^{|\lambda|}\int|P_\kappa|^2d\mu_T$. In
Lean this is \crh{New\.hookNumber} (\crh{src\slash{}Lib\slash{}GLn\slash{}SchurModule\slash{}Basic.lean}).

\begin{remark}[Role in the GRH proof]
$\mathrm{hk}$ normalizes the forms on the auxiliary space $V^\circ$. For the diagram $\mu^-_j$ it is the
frame constant in $\sum_T\langle\eta_T,\xi\rangle\eta_T=\mathrm{hk}^2\,\xi$ (\crh{src\slash{}New\slash{}OneLift\slash{}ComparisonOperator\slash{}GluingMaps.lean}), and it
is the scalar by which Gram matrices are inverted (\crh{src\slash{}Lib\slash{}GLn\slash{}Dual.lean}, \crh{src\slash{}Lib\slash{}GLn\slash{}Branching\slash{}NormBound.lean}). The proof
uses exactly two facts: \crh{New\.hookNumber\_pos} and \crh{New\.hookNumber\_le}, $\mathrm{hk}\le (L^L)^3$ for
diagrams with at most $L$ boxes in total.
\end{remark}

\subsubsection*{The statement}
For a partition $\lambda$, write $H(\lambda)=\prod_{\square\in\lambda}h(\square)$ for the product of its hook
lengths, and $f^\lambda$ for the number of standard tableaux of shape $\lambda$.

\begin{theorem}[Fock hook identity; \hrh{HookRH\.hookNumber\_eq\_prod\_hookProd}]\label{thm:main}
$\displaystyle \mathrm{hk}(\kappa,N)=\prod_{\tau\in\Phi}H(\lambda_\tau)$.
Equivalently, with beta-numbers $\beta^\tau_i=\lambda_\tau(i)+N_\tau-1-i$,
\[
\mathrm{hk}(\kappa,N)\cdot\prod_\tau\prod_{i<j}\bigl(\beta^\tau_i-\beta^\tau_j\bigr)=\prod_\tau\prod_i\beta^\tau_i!\,.
\]
\end{theorem}

The global constant is a product of identical local recipes, one hook product per place. For one matrix
and $v_\lambda=\prod_i\Delta_{i+1}^{\lambda_i-\lambda_{i+1}}$ on the generic $n\times n$ matrix, the identity
reads $\F{v_\lambda}{v_\lambda}=H(\lambda)$; with Tate's Gaussian,
$\int|v_\lambda|^2d\mu_T=\prod_{\square\in\lambda}h(\square)/2\pi$, one factor $h/2\pi$ per box.

\begin{corollary}[Giambelli form; \hrh{HookRH\.hookProd\_mul\_det\_giambelli}]\label{cor:giambelli}
Let $\lambda=(s\mid t)$ in Frobenius coordinates, of rank $d$. Then
\[
\F{v_\lambda}{v_\lambda}\cdot\det\Bigl[\frac{1}{s_i!\,t_j!\,(1+s_i+t_j)}\Bigr]_{i,j<d}=1 .
\]
\end{corollary}
This is the limit $R\to\infty$ of the Giambelli identity for Macdonald's ninth variation of Schur
functions that governs the normalized joint moments \cite[Prop.~18]{De}: there
$\tilde s^{(R)}_\lambda=\det\bigl[\Gamma(R-t_j)/(\Gamma(R+s_i+1)\,s_i!\,t_j!\,(1+s_i+t_j))\bigr]$, whose
entries differ from ours by a row and a column factor, so that
$\tilde s^{(R)}_\lambda=1/\bigl(H(\lambda)\prod_{\square}(R+c(\square))\bigr)$ with $c$ the content; $R$ is the
rank of the dual group in the Howe duality behind the moments. It writes the hook number as a
determinant of size the Durfee rank, in which the arm $s_i$ and the leg $t_j$ interact through the
Cauchy kernel $1/(1+s_i+t_j)$, rather than as a product over boxes; it follows from the decomposition
of the boxes into the Durfee square, the arm diagram and the leg diagram,
$H(\lambda)=\prod_{i,c<d}(s_i+t_c+1)\,H(\mu)H(\rho)$ (\hrh{HookRH\.hookProd\_eq\_durfee}), Frobenius's identity for
the latter two, and the Cauchy determinant. This is the archimedean side of the Giambelli interface;
its finite-place side is in Section~\ref{sec:finite}.

The proof, by induction on the rows and the full columns with a Cayley--Capelli count, is in
Appendix~\ref{app:fock}.

\subsection{Local factors at the finite places: the Hall algebra}\label{sec:finite}
\subsubsection*{The finite-place counterpart of the hook number}
The diagrams $\lambda$ and $\mu^-_j$ live at the infinite places only; at the unramified finite places the
local factors of Rallis' formula depend on the rank alone and tend to $1$ in the stable range. The
counterpart of the hook number is at the chosen places, where the good forms are cut out by the
idempotents $e_c=\sum_g\bigl(\Xi_c(1)/|G|\bigr)\,\overline{\Xi_c(g)}\,g$ of Green's characters $\Xi_c$ of
$G=GL_r(\mathbb F_q)$ attached to labels $c$. The constant $\Xi_c(1)/|G|$ plays the part of
$f^\lambda/|\lambda|!=1/H(\lambda)$, and its exact value is the degree formula of Green and
Deligne--Lusztig (\hrh{HookRH\.GreenDegree\.labelChar\_one\_mul\_eq\_card}),
\[
\Xi_c(1)\cdot q^{r(r-1)/2}\cdot|T_c|=|GL_r(\mathbb F_q)|,\qquad |T_c|=\prod_{P\mid c}(q^{\deg P}-1),
\]
a product over the irreducible factors of the label. The formalization of the GRH proof uses only a
lower bound for this constant, as it uses only an upper bound for the hook number.

In the Hall algebra of class functions on all $GL_n(\mathbb F_q)$, with parabolic induction as product,
the value at the identity of a product of functions of degrees $a$ and $b$ is the Gaussian binomial
$\binom{a+b}{a}_q$ times the product of their values at the identity. In Tate's normalization, with
$\mathrm{vol}\,GL_n(\mathcal O_w)=(q^{-1};q^{-1})_n$, this makes
\[
\psi^T_n(f)=q^{-n(n-1)/2}\,\frac{f(1_n)}{\mathrm{vol}\,GL_n(\mathcal O_w)}
\]
exactly multiplicative on homogeneous class functions (\hrh{HookRH\.specializeT\_mul}): a $q$-analogue of the specialization
$s_\lambda\mapsto f^\lambda/n!=1/H(\lambda)$ that turns the Jacobi--Trudi and Giambelli identities into
determinantal expressions. It sends the trivial character $h_n$ of $GL_n(\mathbb F_q)$ to
$q^{-n(n-1)/2}/(q^{-1};q^{-1})_n$, which is the value of $e_n$, not of $h_n$, at $(1,q^{-1},q^{-2},\dots)$:
Tate's normalization transposes the diagrams. At the level of numbers the identities hold for any base
$x$ that is not a root of unity, in particular for $x=q^{-1}$. With $H_x(\nu)=\prod_\square(1-x^{h(\square)})$
and $(x;x)_n=\prod_{m\le n}(1-x^m)$, the Giambelli form is
\[
H_x(\nu)\cdot\det\Bigl[\frac{1}{(x;x)_{s_i}\,(x;x)_{t_j}\,(1-x^{1+s_i+t_j})}\Bigr]_{i,j<d}
=x^{\sum_{i<j}(s_j+t_j+1)},
\]
with the multiplicative Cauchy kernel $1/(1-x_iy_j)$, $x_i=x^{1+s_i}$, $y_j=x^{t_j}$, in place of
$1/(1+s_i+t_j)$ (\hrh{HookRH\.qHookProd\_mul\_det\_qGiambelli}).

\subsubsection*{Schur classes and Giambelli's identity in the Hall algebra}
These numeric identities are the images of identities among class functions. The Jacobi--Trudi
determinant of trivial characters, with the columns in the standard order, is the Schur class $s_\nu$,
homogeneous of degree $|\nu|$. Its value at the identity does not depend on any normalization: with
$n(\nu)=\sum_i i\,\nu_i$,
\[
s_\nu(1_n)\cdot\prod_\square\bigl(q^{h(\square)}-1\bigr)=q^{n(\nu)}\prod_{m\le n}(q^m-1),
\]
Green's degree formula for the unipotent character of $GL_n(\mathbb F_q)$ attached to $\nu$ (\hrh{HookRH\.HallIdentity\.schur\_apply\_one\_mul\_hookProd}). That
$s_\nu$ is that character (up to sign) is Green's theorem, which is not formalized here; its degree is.
In Tate's normalization, $\psi^T_{|\nu|}(s_\nu)\cdot H_{q^{-1}}(\nu)=q^{-n(\nu')}$, the principal
specialization $s_{\nu'}(1,q^{-1},q^{-2},\dots)$ of the transposed diagram.

The Giambelli identity holds in the Hall algebra, as class functions and in any normalization (\hrh{HookRH\.schur\_eq\_det\_giambelliMatrix}):
for $\nu$ of Durfee rank $d$ with Frobenius coordinates $(s\mid t)$ and the hook classes
$s_{(a\mid b)}=s_{(a+1,1^b)}$,
\[
s_\nu=\det\bigl[s_{(s_i\mid t_j)}\bigr]_{i,j<d}.
\]
(The proof is in Appendix~\ref{app:finite}.) In Tate's
normalization the hook classes specialize to the entries of the $q^{-1}$-Giambelli matrix up to a row
factor, $\psi^T(s_{(a\mid b)})\,(q^{-1};q^{-1})_a(q^{-1};q^{-1})_b(1-q^{-1-a-b})=q^{-a(a+1)/2}$, and
\[
\psi^T\bigl(\det[s_{(s_i\mid t_j)}]_{i,j<d}\bigr)\cdot H_{q^{-1}}(\nu)
=\prod_i q^{-s_i(s_i+1)/2}\cdot q^{-\sum_{i<j}(s_j+t_j+1)}:
\]
at the chosen finite places, the Giambelli determinant of class functions has the same shape as the
Giambelli expression of the hook numbers at the infinite places (Corollary~\ref{cor:giambelli}), with
the multiplicative Cauchy kernel in place of the additive one. This is the interface at which
infinite and finite places can be interleaved.

\subsubsection*{The label characters of the proof: power sums}
The characters $\Xi_c$ that the proof uses at the chosen places are class functions in the same Hall
algebra, and their exact degree gives their specialization: for a label $c$ of degree $r$,
\[
\psi^T_r(\Xi_c)=\prod_{P\mid c}\frac{1}{1-q^{-\deg P}},
\]
a product of local Euler factors (\hrh{HookRH\.specializeT\_labelChar}). This is the specialization of a product of power sums, not of a
Schur class. Define the power-sum classes through the hooks, by the Murnaghan--Nakayama rule for a single
border strip, $p_n=\sum_{a+b+1=n}(-1)^b s_{(a\mid b)}$. Cauchy's $q$-binomial theorem gives
$\psi^T(p_n)=(-1)^{n-1}/(1-q^{-n})$, the local factor $(1-q^{-s})^{-1}$ at $s=n$ up to sign. Hence
\begin{align*}
\psi^T_r(\Xi_c)&=\prod_{P\mid c}(-1)^{\deg P-1}\psi^T(p_{\deg P})\\
&=\prod_{P\mid c}\ \sum_{a+b+1=\deg P}(-1)^{b+\deg P-1}\,\psi^T\bigl(s_{(a\mid b)}\bigr):
\end{align*}
the identity coefficient that the proof bounds for its good-form idempotents is a product of local Euler
factors, each an alternating sum over hooks. That $\Xi_c=\prod_{P\mid c}(-1)^{\deg P-1}p_{\deg P}$ as class
functions (Green's characteristic map) is not formalized; only the specializations are compared.

\subsubsection*{The same shape at every place}
In Tate's normalization the archimedean Fock moment has a conjectural counterpart at every finite place,
whose radial and angular parts are the Godement--Jacquet and Gindikin--Karpelevich local factors;
the specializations above are its depth-zero shadow, matching the infinite places in shape (Giambelli, Cauchy kernel).

\subsection{Lower order terms}\label{sec:lower}
\subsubsection*{Where the proof removes them}
The exact formula of Section~\ref{sec:gram} has only a leading term. The lower order terms exist in the
formalization, and the proof removes them by its choice of data, at two places.

\emph{Doubling.} The inner product formula comes from the Siegel--Weil formula in Weil's range
(\crh{New\.SiegelWeil\.siegel\_weil}), which writes the mean of a theta function as the sum of the zero terms over all
rational Lagrangians, an Eisenstein series as a sum over $P\backslash G$. Applied to $S\oplus S^-$ it gives
the doubling identity, and the Lagrangians fall into orbits according to their intersection with the
diagonal, as in the doubling method of Piatetski-Shapiro and Rallis. The data of the proof are
\emph{clean} (\crh{New\.SiegelWeil\.IsClean}: all signs agree, or the datum is supported at one finite place on matrices of
full rank), and for clean data only the Lagrangians that are graphs of isometries contribute
(\crh{New\.SiegelWeil\.exists\_graph\_eq\_of\_zeroTerm\_ne\_zero}). Only the open orbit survives, and what is left is a
single product over the places (\crh{New\.SiegelWeil\.rallisSeries\_union}).

\emph{The tower.} The constant term of a theta integral along an isotropic line unfolds through Poisson's
formula on the line, which in Tate's thesis produces two boundary terms, the values at $0$ on either
side. The ramified data of the proof make both vanish, so that Tate's integral is entire and the
constant term is a single term, Tate's integral times the theta integral of the smaller pair
(\crh{New\.Exchange\.exists\_zetaIntegral}); along the tower this gives the recursion
$L_*(z+1)=L^\sharp(z+1)^2L_*(z)$.

In both places a sum of several terms is reduced to one. The model for such sums is the constant term of
an Eisenstein series, a sum over Weyl group elements $w$ of
$\prod_{\alpha>0,\,w\alpha<0}\Lambda(\langle\beta,\alpha\rangle)/\Lambda(\langle\beta,\alpha\rangle+1)$: each
term is a product over the places, but with one $w$ for all the places, so the sum does not factor over
the places, and only one term is a product of the local moments. (The orbits of the doubling method are
double cosets $P\backslash G/(G\times G)$ rather than Weyl group elements; the analogy is in this structure,
not in an identity.) Computing the other terms, for data that do not remove them, is the counterpart
here of the lower order terms of \cite{DeL}.

\subsubsection*{A Giambelli form of the type of \cite{DeL}}
In \cite{DeL} the coefficients of the moment polynomial are sums, over pairs of partitions
$(\kappa,\lambda)$, of an arithmetic factor times the number of standard tableaux of a $k\times k$ square
with $\kappa$ and $\lambda$ removed at its two corners; by Olshanski--Regev--Vershik these numbers are
Frobenius--Schur functions of the small partitions at the shifted Frobenius coordinates of the square,
and the Giambelli formula for Frobenius--Schur functions makes them determinants of the size of the
Frobenius rank of the small partition. The same mechanism applies to the hook numbers of the proof: for
$\nu$ inside an $a\times b$ box with complement $\nu^\circ$ (rotated),
$H(\nu)=H(a\times b)\big/F\!s_{\nu^\circ}\bigl(x(a\times b);y(a\times b)\bigr)$, with
$H(a\times b)=G(a+b+1)/(G(a+1)G(b+1))$. For the staircase $\mu^-_j$ the box is $q\times W$,
$W=B+(g-1)(q-1)$, and the complement is the staircase $((q-1)(g-1),\dots,g-1)$, which depends on $q$ and
$g$ only: per place,
\[
\mathrm{hk}(\mu^-_j)^{1/f}=\frac{G(q+W+1)}{G(q+1)\,G(W+1)}\cdot\frac{1}{F\!s_{((q-1)(g-1),\dots,g-1)}\bigl(x(q\times W);y(q\times W)\bigr)},
\]
a Barnes $G$ factor in $B$ divided by a Giambelli determinant whose entries are polynomial in $B$; in the
cases computed ($q\le4$, $g\le4$) the denominator is a polynomial in $B$ of degree the size of the
complement (exact arithmetic). This is the shape of \cite[Theorem~4]{DeL}, $g_k B(k)/(k^2)_N$, with
$\mathrm{halfGap}$ in the role of $k$: the leading term is the box, the lower order terms are indexed by
the small complement.

\subsection{Accounting of the bounds}\label{sec:bounds}
The proof bounds every constant that we have computed exactly, and it bounds them generously; the
conclusion is not affected, but the size conditions on the parameters are. We take the hook number of
the auxiliary forms as the test case, and follow its bound to the size conditions of the proof.

\subsubsection*{The diagram $\mu^-_j$}
In the comparison operator of the $j$-th lift, the forms on the auxiliary space $V^\circ$ carry the
weight of a diagram $\mu^-_j$: at each infinite place $\tau$ the archimedean weight of the $j$-th descent
pair (the lift from $U(W_j)$, $W_j$ definite of rank $r$, to $U(V_j)$, $V_j=I_{r+t}$) is a pair of diagrams
$\mu^\pm$, one for each sign of the basis of $W_j$, and \crh{New\.DescentPair\.colsMinus} gives the number of columns of
$\mu^-$ of each height, read off from the target parameters and the weight of the lift. For the data of
the proof $\mu^-_j$ is the same staircase at every place, with $q=m-j$ rows: $g-1$ columns of each height
$h<q$ and $B$ of height $q$, for every $1\le j\le m$ (\hrh{HookRH\.Staircase\.colsMinus\_eq}). Hence
$\mathrm{hk}(\mu^-_j)=H(\lambda)^f$ is a pure power of one local hook product
(\hrh{HookRH\.FrameConstant\.hookNumberMinus\_eq\_pow}), with
\[
\mathrm{hk}(\mu^-_j)\cdot\Bigl(g^{\binom{q}{2}}\prod_{v<q}v!\Bigr)^{f}=\Bigl(\prod_{u<q}(B+g u)!\Bigr)^{f},
\]
a ratio of Barnes-type products.

\subsubsection*{The bound of the proof, and sharper ones}
The proof bounds $\mathrm{hk}(\mu^-_j)$ by $e^{x^{999}}$ (\crh{New\.Rows\.hookNumberMinus\_le}) in two crude steps.
First, $\mu^-$ has at most $t$ rows and at most $\Delta=g$ columns of each height, so over the $f=|\Phi|$
infinite places it has at most
\[
L=f\,t^2\Delta=50\,f\,r^{10}
\]
boxes, with $t=5r$ and $\Delta=\mathrm{gap}=2r^8$ (\crh{New\.Rows\.sum\_mul\_colsMinus\_le}). Second, for a product of
minors with $d$ boxes in all, expanding gives at most $d!$ monomials whose pairwise Fock pairings are at
most $d!$, so $\mathrm{hk}\le(d!)^3\le(L^L)^3$ (\crh{New\.hookNumber\_le}). Both steps are loose; we
replace them by three bounds of increasing precision.
\begin{itemize}
\item \emph{By the size.} The staircase has $q$ rows, not $t$, and its columns stop at height $q$: at
each place $|\mu^-_j|=qB+(\Delta-1)\binom q2\le\frac\Delta2\,q^2$ (\hrh{HookRH\.ExactBoxes\.boxes\_colsMinus\_eq},
\hrh{HookRH\.ExactBoxes\.boxes\_colsMinus\_le}), so the true size is smaller than $L$ by a factor of at least
$2t^2/q^2=50r^2/q^2$ (\hrh{HookRH\.ExactBoxes\.two\_mul\_sq\_t\_mul\_boxes\_le}), where $q<m<r/100$; accordingly
$\mathrm{hk}(\mu^-_j)\le(q\Delta+t)^{f\Delta q^2/2}$ (\hrh{HookRH\.ExactBoxes\.hookNumberMinus\_le\_staircase}).
\item \emph{By the Durfee rank and the first arm and leg.} For a partition $\nu$ of Durfee rank $d$, first
arm $a_1=\nu_0-1$ and first leg $b_1=\ell-1$, every hook is at most the corner hook $a_1+b_1+1$, and the
diagram is covered by its first $d$ rows and $d$ columns, so
\[
|\nu|\le d(a_1+b_1+2-d)\le\ell\,\nu_0,\qquad H(\nu)\le(a_1+b_1+1)^{d(a_1+b_1+2-d)}
\]
(\hrh{HookRH\.sum\_le\_durfee}, \hrh{HookRH\.hookProd\_le\_durfee}), the crude counterpart of the exact Durfee
decomposition of Section~\ref{sec:arch}. For $\mu^-_j$, $d\le\ell\le q$ and $\nu_0\le q\Delta$, so
$\mathrm{hk}(\mu^-_j)\le(q\Delta+q)^{fq^2\Delta}$ (\hrh{HookRH\.DurfeeStaircase\.hookNumberMinus\_le\_durfee}): the base drops from
$L\approx x^{61}$ to $q\Delta+q\approx x^{40.5}$, and the exponent is within a factor $2$ of the exact size,
a staircase not being a fat hook. The gain over the number of boxes is largest for diagrams with many
rows and many columns but a small Durfee square, such as the perturbations of~\cite{DeL}.
\item \emph{Exactly.} $\log\mathrm{hk}(\mu^-_j)=f\bigl(\sum_{u<q}\log(B+gu)!-\binom q2\log g-\sum_{v<q}\log
v!\bigr)$, of order $f\frac\Delta2q^2\log(q\Delta)\approx x^{52}$ up to logarithms: the arms, not the Durfee
rank, carry the size.
\end{itemize}

\subsubsection*{The exponent $999$}
The last step of the proof bounds every fixed polynomial in the parameters by $x^{999}$ at once
(\crh{New\.Data\.le\_of\_hasLogBound}), so these gains show only once that exponent is made explicit, estimate by
estimate. The exponent is used three times, with the sizes $f\approx x^{11}$, $r,t\approx x^5$,
$\Delta\approx x^{40}$, $m\approx x^{1/2}$ of the data (\hrh{HookRH\slash{}Rewrite\slash{}Bounds\slash{}ExplicitExponents.lean}).

\medskip
\noindent{\small\begin{tabular}{@{}P{0.3\textwidth}P{0.28\textwidth}P{0.36\textwidth}@{}}
\hline
use of $x^{999}$ & with the proof's bounds & with the staircase\\\hline
hook number of $\mu^-_j$ & $3L^2\le x^{123}$ & $\mathrm{hk}\le e^{x^{54}}$\\
column fillings of $\mu^-_j$ & $L(t+1)\le x^{67}$ & at most $e^{x^{54}}$\\
twist errors & --- & negligible with exponent $49$, from $\log n_{\mathrm{Aut}}\le x^{32}$\\
\hline
\end{tabular}}
\medskip

\noindent Downstream, the archimedean bound of one lift closes with $6x^{54}\le A/2$ in place of
$6x^{999}\le A/2$ (\hrh{HookRH\.ExplicitExponents\.card\_prod\_mul\_card\_tightFrameIndex\_mul\_sq\_le\_54}), and the height budget of
the twist ratios with $x^{49}\le x_1$ in place of $x^{999}\le x_1$
(\hrh{HookRH\.ExplicitExponents\.sum\_twistError\_mul\_log\_le\_x\textsubscript{1}}). So $999$ can be replaced by $54$ throughout, and
these are the least exponents that the size estimates of the proof give ($53$ and $48$ fail). The budget
$A=fmb\log^2b$ is so much larger, with $b\ge x_1^{100}\ge x^{10^5}$, that the first two uses never
constrained the parameters; the third is the one place where the exponent meets the hierarchy of scales,
through $x^{999}\le x_1$, and it needs only $x^{49}\le x_1$.

\subsubsection*{The other exponents}
The same search applies to the other negligible quantities of the proof. The valuations of the bound for
odd Galois cohomology classes are negligible with the exponent $2000$
(\crh{New\.Selmer\.isNegligible\_padicValNat\_oddClassBound}), and $298$ suffices
(\hrh{HookRH\.OtherExponents\.isNegligible\_padicValNat\_oddClassBound\_298}; $297$ fails); the
denominator errors are negligible with the exponent $4000$
(\crh{New\.Selmer\.isNegligible\_denominatorError}), and $918$ suffices
(\hrh{HookRH\.OtherExponents\.isNegligible\_denominatorError\_918}; $917$ fails), the constant being
driven by $\mathrm{halfGap}^{22}\approx x^{880}$ and not by the odd class bound. Both are compared with the
denominator budget, of the size of $b$, and not with $x_1$.

\subsubsection*{The hierarchy of scales}
The data of the proof come with five inequalities between their scales
(\crh{New\.Data\.scale\_inequalities}), among them $x^{1000}\le x_1$ and $x_1^{100}\le b$, and every
comparison of sizes in the proof is decided from them. To find which steps need $x^{1000}\le x_1$, we
rebuilt a private copy of the condensed proof with this inequality weakened to $x^K\le x_1$, the exponent
of the twist errors lowered to $49$ as above, and nothing else changed, and listed the proofs that fail
(\hrh{scripts\slash{}scale\_audit.sh}).

\medskip
\noindent{\small\begin{tabular}{@{}P{0.1\textwidth}P{0.86\textwidth}@{}}
\hline
$K$ & proofs that fail\\\hline
$1000$ & none (the proof as it stands)\\
$290$ & none: the whole proof builds, including the final statement\\
$280$, $250$ & \crh{src\slash{}New\slash{}Spanning\slash{}Bessel\slash{}FillingData.lean}: the shape of the Bessel spanning, $(200\,f\,k\,\mathrm{rd}_E)^{1000}\le b$\\
$200$ & the same\\
$175$, $150$ & the same, and \crh{src\slash{}New\slash{}UpperBound\slash{}Kernels\slash{}DefiniteKernelSize.lean}: $k\cdot 4\log M+e\le x_1$, with $k\approx x^{80}$ and $e$ a constant times $(q_1k)^2$\\
$100$ & the same two, and \crh{New\.Selmer\.crystallineSizes\_data}: $h^3G\ll b$ with $G=a/x_1$, that is $99\,x\,h^3\lesssim x_1$\\
\hline
\end{tabular}}
\medskip

\noindent So the exponent $1000$ can be lowered to $290$ with no other change than $999\to49$. Only two
steps constrain $x_1$ directly, the size of the definite kernels (about $x^{185}$) and the crystalline
bound (about $x^{121}$). The step that binds, the shape of the Bessel spanning, is a condition on $b$,
$b\ge x^{28000}$ or so, which reaches $x_1$ only through $x_1^{100}\le b$; with that inequality
strengthened instead, $x_1$ could be lowered to about $x^{200}$.

\subsubsection*{The gap}
The gap $\Delta=2\,\mathrm{halfGap}$ between the weights of consecutive lifts is set to $2r^8$, of size
$x^{40}$, and enters every estimate sized by the diagrams $\mu^-_j$. The same experiment, now varying the
definition of $\mathrm{halfGap}$ and its two size estimates, gives the following
(\hrh{scripts\slash{}scale\_audit.sh} with \lean{GAP=1}).

\medskip
\noindent{\small\begin{tabular}{@{}P{0.24\textwidth}P{0.72\textwidth}@{}}
\hline
$\mathrm{halfGap}$ & proofs that fail\\\hline
$r^8$ & none (the proof as it stands)\\
$r^7$ & \crh{src\slash{}New\slash{}Spanning\slash{}Bessel\slash{}FillingData.lean} and \crh{src\slash{}New\slash{}Determinant\slash{}AuxiliaryForms\slash{}DeepLevelVanishing.lean}: a discrete-series parameter must have a gap at least $r^7$, a threshold written in the proof\\
$r^7$, or $r^6m^9\approx x^{34.5}$, with the threshold $r^7$ replaced by $r^6m^8$ & none: the whole proof builds\\
$r^5$ & also \crh{src\slash{}New\slash{}OneLift\slash{}ComparisonOperator\slash{}ExchangeData.lean} ($300\,n_*+t\le\mathrm{halfGap}$, $n_*=2ft^3\approx r^{5.2}$) and \crh{src\slash{}New\slash{}Spanning\slash{}Multiplicities\slash{}EqualMultiplicities.lean} (a threshold for cuspidality)\\
$r^4$ & also the crystalline bound ($99\,(kt)^2\lesssim h$)\\
\hline
\end{tabular}}
\medskip

\noindent The binding condition is that of the discrete series: the threshold must exceed
$10^{30}(\mathrm{rank}^2\log\beta)^3$, which is about $r^6\log^3\beta$, and with the proof's choice
$\beta=\sqrt M^{\lceil x\rceil}$ about $r^6x^3$ up to logarithms. The proof rounds this up to $r^7$ and
takes $\mathrm{halfGap}=r^8$; the room is a factor $r^2/m^9\approx x^{5.5}$. Going below $r^6$ would require a
smaller $\beta$, itself a choice by the long side, or a sharper form of the discrete-series estimate,
whose $r^6$ is the cube of the square of the rank.

\subsubsection*{An ablation on the type of recursion}
The results of this subsection can be read as an ablation on the type of recursion of
Section~\ref{sec:recursion}. Each crude bound of the proof measures an object by its long side: the
diagrams $\mu^-_j$ by their $t$ rows and their $\Delta$ columns of each height, the index sets of the
definite kernels by $\Delta$. This is what a recursion on rows and columns sees. Replacing it by the
short side, the Durfee rank, the first arm and leg, or the rank of the index sets, is what a recursion
on hooks sees. We change one such bound at a time, keep the rest of the proof as it is, and record
which size conditions move.

\medskip
\noindent{\small\begin{tabular}{@{}P{0.2\textwidth}P{0.22\textwidth}P{0.24\textwidth}P{0.26\textwidth}@{}}
\hline
step & by the long side (rows, columns) & by the short side (Durfee rank, arms, legs, rank) & effect on the hierarchy\\\hline
hook number of $\mu^-_j$ & $(L^L)^3$, $3L^2\le x^{123}$ & $(q\Delta+q)^{fq^2\Delta}$, $\le e^{x^{54}}$ & none: absorbed by $A$\\
column fillings of $\mu^-_j$ & $(t+1)^L$, $L(t+1)\le x^{67}$ & staircase count, $\le e^{x^{54}}$ & none: absorbed by $A$\\
definite kernels & $|N|,|L|\le\Delta$: about $x^{185}\le x_1$ & $|N||L|\le 20rm$: $x^{40}\le x_1$ & removes one of the two direct constraints on $x_1$\\
crystalline bound & $h^3G\ll b$: about $x^{121}\le x_1$ & --- (not a question about partitions) & unchanged\\
Bessel spanning & $(200fk\,\mathrm{rd}_E)^{1000}\le b$ & --- (field arithmetic and rank) & unchanged; binds\\
\hline
\end{tabular}}
\medskip

\noindent The definite kernels are \hrh{HookRH\.KernelSize\.M\_pow\_mul\_card\_mul\_exp\_le\_x40}, with the
four index sets at which the condensed proof uses the lemma bounded in
\hrh{HookRH\.KernelSize\.card\_added\_le} and its neighbours. With the short side, the direct
constraints on $x_1$ are the crystalline bound (about $x^{121}$), the twist errors ($x^{49}$) and the
kernels ($x^{40}$); the hierarchy stays at $x^{290}$, because the binding step, the Bessel spanning, is
not a question about partitions. The recursion on hooks thus clarifies which constraints are artefacts
of measuring by the long side, and which are not.

These results are very preliminary. The exponents are those that the proof's own size machinery
(\crh{New\.Data\.le\_of\_hasLogBound}) can certify, with its rounding; only one inequality of the
hierarchy, $x^{1000}\le x_1$, has been varied, the four others staying as they are; and each ablation
changes one bound in a private copy of the condensed proof, which is not modified. A successful rebuild
checks that every estimate of the proof still holds on the same data, the kind of joint compatibility
of hypotheses that \cite{As} singles out as the point where AI-assisted proofs need checking. We do not claim an
improvement of the proof, whose conclusion does not change. The purpose is to explore the options that
these tools afford, anchored references to declarations, private rebuilds of a pinned proof, and a
decision procedure for its size conditions, for asking which of its estimates are tight and what each
choice of recursion costs.

\subsection{What remains}\label{sec:remains}
The determinants $\det R_j$ of the series of Rallis' formula, which should factor through the Hecke
eigenvalues on the target forms into local factors, starting from the multiplicativity of the Rallis
series over the places (\crh{New\.SiegelWeil\.rallisSeries\_union}); the comparison determinant, which the proof bounds by
counts of classes and denominators; the lower order terms, for data that do not remove them; the conjectural local moment formula;
the other uses of the hierarchy of scales; and, in the formalization,
explicit Haar measures, without which the constants of the constant term are not numbers.

\subsubsection*{What remains asymmetric}
The frame is now the same at every place: one Gram determinant, a local bound at each place at its local
twist, and one product formula. The local combinatorics is parallel too: at the infinite places the hook
numbers, moments of Tate's Gaussian, at the chosen finite places the Schur classes, each with a
Jacobi--Trudi and a Giambelli expression, and in Tate's normalization the local factors are values of
local zeta integrals at both kinds of places. The local computations of the proof are not yet parallel.
At the archimedean places the bounds are exact formulas (Rallis' inner product formula, hook products);
at the finite places they are inequalities (integrality, divisibility of derivatives, the prime sums).
The label characters of the proof are tied to the hooks only through their specializations; that $s_\nu$
is the unipotent character attached to $\nu$ and that $\Xi_c$ is a product of power sums (Green's
theorem), and the full change of basis between power sums and Schur classes, are not formalized.

\section{Further work}\label{sec:further}

\subsection*{Ribbons of a fixed length}
The two types of recursion of Section~\ref{sec:recursion}, by rows and columns and by hooks, are not
the only ones. A third organizes partitions by ribbons (border strips) of a fixed length $g$: every
partition is obtained from its $g$-core by adding ribbons of length $g$, and is determined by its
$g$-core and its $g$-quotient, which record it on the $g$-abacus, one runner per residue of its
beta-numbers modulo $g$. This recursion appears in three places of the proof, with three different
values of $g$, which we make explicit.

\emph{The label characters at the chosen places: $g=\deg P$, and $g=r$ at the primitive place.} The good
forms are cut out at the chosen places $w$ above $p_0,p_1$ by the idempotents of Green's characters
$\Xi_c$ of $GL_r(\mathbb F_q)$, where $r$ is the rank of $Y_0$ (of size $x^5$) and $q=q_w$ is a level
prime. The labels $c$ are monic squarefree polynomials of degree $r$ with $c(0)\ne0$, and the proof uses
good tuples of labels (\crh{New\.goodTuples}): every label is allowed, without roots of unity of a given
order, and at least one place carries a primitive label, irreducible of degree $r$, whose root generates
$\mathbb F_{q^r}^\times$. Since $\Xi_c=\pm\prod_{P\mid c}p_{\deg P}$, and a power sum $p_n$ is by the
Murnaghan--Nakayama rule a single ribbon of length $n$, the alternating sum of the hook classes of size
$n$, expanding $\Xi_c$ into Schur classes adds one ribbon of length $\deg P$ for each irreducible factor
$P$ of the label. At the primitive place the label is irreducible and $\Xi_c=\pm p_r$ is a single ribbon
of length $g=r$: the cuspidal character attached to the anisotropic torus $\mathbb F_{q^r}^\times$. At the
other places the lengths are the degrees of the factors of an allowed label, which sum to $r$ and are not
controlled. The change of basis from power sums to Schur classes is not formalized
(Section~\ref{sec:remains}); its specializations are.

\emph{The diagrams at the infinite places: $g=\Delta=2r^8$.} The lifts of the tower have weights
$\kappa_j=\kappa+(j+\frac12)\Delta$, spaced by the gap $\Delta$ (\crh{New\.Data\.liftWeight\_eq}), and this
spacing makes the beta-numbers of $\mu^-_j$ the progression $B,B+\Delta,\dots,B+(q-1)\Delta$. So
$g=\Delta$, a parameter chosen by the proof to keep the weights of the lifts apart, with no arithmetic
meaning of its own. On the $\Delta$-abacus all the beads of $\mu^-_j$ lie on one runner, at its lowest
levels; since $B=\mathrm{halfGap}-\lfloor t/2\rfloor-1<\Delta$, none can move down. Hence $\mu^-_j$ is a
$\Delta$-core, with empty $\Delta$-quotient: no ribbon of length $\Delta$ can be removed, and no hook length
is divisible by $\Delta$ (checked in exact arithmetic). The whole diagram is recorded by the number $q$
of beads on a single runner, and the next stage of the chain adds one bead on the same runner. Here the
ribbons appear by their absence.

\emph{Gauss's formula: $g=\Delta$ at the infinite places, $g=r$ at the primitive place.} At the infinite
places the hook number is a product of factorials along the progression of step $\Delta$, which Gauss's
multiplication formula regroups as values of $\Gamma$ on a grid of spacing $1/\Delta$; this is the source of
its Barnes structure. At the primitive finite place the same formula holds with $g=r$, and there it is a
theorem rather than an analogy: the specialization of the label character is
\[
\psi^T_r(\Xi_c)=\frac1{1-q^{-r}}=\zeta_w(r)=\prod_{\chi^r=1}\zeta_w(1,\chi)
\]
(\hrh{HookRH\.specializeT\_labelChar}), the Euler factor at $s=1$ of the unramified extension of degree
$r$, whose multiplicative group is the torus of the label. At that place the label character, the
ribbon of length $r$ and Gauss's formula of order $r$ are one object. The twists of the chain do not give
a third value: the $m$-fold twists $\vartheta$ are tamely ramified at the places of $Q$, where their local
$L$-factors are $1$, and the exact formula of Section~\ref{sec:gram} sees there only the Euler factors
$\prod_{i=t+1}^{t+r}(1-q_w^{-i})$, which do not involve $\vartheta$.

So the language of ribbons is common to the two sides, but the values of $g$ differ: $r$ at the finite
places, where it is a degree, and $\Delta=2r^8$ at the infinite places, where it is a spacing chosen by the
proof. Whether a tower whose gap is tied to $r$ or to the degrees of the labels would let both sides use
the same $g$, or whether the mismatch is itself one of the asymmetries between the places, is open.

\subsection*{A finer recursion, and the exponents}
This suggests a finer notion of recursion, over $g$-cores and $g$-quotients rather than over boxes or
hooks, that might help to reduce the exponents of Section~\ref{sec:bounds}. The exact hook number is
intrinsic, $\log\mathrm{hk}(\mu^-_j)\approx f\frac\Delta2q^2\log(q\Delta)$, and no recursion lowers it. But
several estimates of the proof count objects box by box, with a size of order $\Delta q^2$, while in
abacus coordinates the diagrams of the proof are described by $O(q)$ numbers, the charges of the runners
and the (here empty) quotients. Estimates stated in these coordinates, for the column fillings, for the
index sets and the denominators attached to the diagrams, and perhaps for the counts of the Bessel
spanning that bind the hierarchy of scales, could depend on $q$ and on $\Delta$ separately rather than
on their product. Whether this happens, and whether a recursion over $g$-quotients is also one that Lean
can evaluate and that its libraries support, is open. Related directions are a Giambelli form of the
Bump--Diaconis--Tracy--Widom limit (Section~\ref{sec:rmt}), an audit of the four other inequalities of
the hierarchy of scales, and the factorization of the Rallis determinants into local factors.

More generally, we see this note as a starting point. The questions it raises, which estimates of a long
formal proof are tight, which symmetries it breaks and at what cost, which earlier arguments it reuses and
under which hypotheses, are questions that the abundance of formal proofs makes both pressing and, with
suitable tools, newly tractable. We would welcome comments, corrections and alternative approaches.

\appendix
\section{Normalizations in the formalization}\label{app:places}
The formalization of the GRH proof does not fix measures: its Haar measures are Mathlib's
\ml{MeasureTheory\.Measure\.haar}, normalized by an arbitrary compact set, so the constant in its formula for the constant
term of a theta integral (\crh{New\.Exchange\.exists\_zetaIntegral}), a product of an unfolding constant, a line
constant and the volume of the unit ideles, is only known to be positive and independent of the
character. In Tate's normalization its archimedean part would be the value of $\zeta_{\mathbb C}$ above
and the volume of the unit ideles would be $1$.

Mathlib's \ml{NumberField} normalizes the absolute values of a number field $K$ almost as Tate does:
at a finite place $|x|_v=N(v)^{-v(x)}$, Tate's normalized absolute value; at an infinite place
$w(x)=|\varphi(x)|$, the absolute value of an embedding, unsquared also at a complex place, and the
square that Tate puts into $|z|_{\mathbb C}=|z|^2$ (the modulus of $2\,dx\,dy$) reappears as the
multiplicity $\mathrm{mult}\,w=2$ in the product formula
$\prod_w w(x)^{\mathrm{mult}\,w}\prod_v|x|_v=1$ (\ml{NumberField\.prod\_abs\_eq\_one}). In the part of
the proof studied here, \ml{NumberField\.InfinitePlace} indexes the archimedean data, the Fock spaces
and the diagrams $\lambda_\tau$, one per complex place and with no multiplicity. The heights of the
proof do not use the places of a number field at all. A height bound (\tc{TauCeti\.PrimePadicIso\.HeightLe}) asks for
$|\sigma(H)|\le e^\alpha$ for every automorphism $\sigma$ of $\mathbb C$ and
$|\iota(Hy_\iota)|_\ell\le\ell^{h_\ell}$ for every isomorphism $\iota\colon\mathbb C\simeq\overline{\mathbb Q}_\ell$,
at the cost $\alpha+\sum_\ell h_\ell\log\ell$: a supremum over the conjugates rather than a product over
the places, with unsquared absolute values, each prime counted once, and no local degrees. The product
formula enters only over $\mathbb Q$, for the norm of $H$ from $\mathbb Q(H)$, where the degree
$[\mathbb Q(H):\mathbb Q]$ multiplies every term and cancels (\tc{TauCeti\.PrimePadicIso\.HeightLe\.nonneg\_of\_one}). This is the
absolute, degree-normalized height: grouping the conjugates of $H$ by place weights a place $v$ of
$K=\mathbb Q(H)$ by its local degree $[K_v:\mathbb Q_p]$, which turns $|\cdot|_\iota$ into Tate's
$|\cdot|_v$ (a complex place being counted through its two conjugate embeddings), up to the global
degree. The place-by-place presentation of Section~\ref{sec:gram} keeps the embeddings and the supremum
of the proof; Tate's normalization is used for the local measures and the local factors, for which the
Fischer pairing and the specialization $\psi$ are the algebraic substitutes in the formalization.

\section{The proof of the Fock hook identity}\label{app:fock}
(i) \emph{Places.} The blocks use disjoint variables, so
\[
\F{\textstyle\prod_\tau p_\tau}{\textstyle\prod_\tau p_\tau}=\prod_\tau\F{p_\tau}{p_\tau}.
\]
(ii) \emph{One square matrix.} The Fischer pairing is invariant under
injective renaming of variables; a diagram with $\ell(\lambda)<n$ only uses the top-left $\ell\times\ell$
block, and $H$ ignores empty rows. Theorem~\ref{thm:main} then follows by induction on columns from the
next proposition, since adding a full first column to $\mu$ multiplies $H$ by $\prod_i(\mu_i+n-i)$.

\begin{proposition}[Column step]\label{prop:step}
For $\mu$ with at most $n$ rows,
$\|v_\mu\det X\|_F^2=\prod_{i=0}^{n-1}(\mu_i+n-i)\cdot\|v_\mu\|_F^2$.
\end{proposition}

\begin{proof}[Proof outline]
\emph{Adjunction.} $\det(\partial)=\sum_\sigma\sgn\sigma\prod_i\partial_{\sigma(i),i}$ is adjoint to
multiplication by $\det X$, so $\|v_\mu\det X\|^2=\F{v_\mu}{Q}$ with $Q=\det(\partial)(v_\mu\det X)$.

\emph{Raising operators.} Let $L_{ab}=\sum_j x_{aj}\partial_{bj}$ and $R_{ab}=\sum_i x_{ia}\partial_{ib}$. For
$a<b$ they kill every leading minor; $L_{aa},R_{aa}$ act on $v_\mu$ by $\mu_a$. Since $L_{ab}^*=L_{ba}$
and $L_{ba}$ is a derivation killing $\det X$, pairing against arbitrary $g$ shows that $Q$ is killed by
the raising operators and has weight $\mu$. The pairing is non-degenerate.

\emph{Uniqueness (analytic input).} A polynomial of bi-weight $\mu$ killed by the raising operators is a
multiple of $v_\mu$: invariance under unitriangular matrices and density of the Gauss decomposition
$X=LDU$ reduce it to diagonal matrices \cite{GW}. Hence $Q=\kappa(\mu)\,v_\mu$, and $\kappa(\mu)=Q(I)$
since $v_\mu(I)=1$.

\emph{The constant is a count.} Translation by $I$ commutes with $\partial$, so $Q(I)=\Psi_{[n]}$, where
for $R\subseteq[n]$ and a polynomial $G$,
\[
\Psi_R(G)=\sum_{\sigma\,\text{fixing }R^c}\sgn\sigma\cdot[x^{e_\sigma|R}]\,G(I+X),\qquad
e_\sigma|R=\textstyle\sum_{i\in R}[\sigma(i),i].
\]
Expanding $\Delta_k(I+X)$ and splitting squarefree coefficients of products over subsets gives
$\Psi_R\bigl(\Delta_k(I+X)\,G\bigr)=\sum_{A\subseteq R\cap[0,k)}|A|!\;\Psi_{R\setminus A}(G)$, and by
induction on the smallest element of $R$, for any heights $h_p\le n$,
\[
\Psi_R\Bigl(\prod_p\Delta_{h_p}(I+X)\Bigr)=\prod_{r\in R}\Bigl(\#\{p:h_p>r\}+\#\{j\in R:j>r\}\Bigr).
\]
For $v_\mu\det X$, row $r$ meets $\mu_r+1$ minors and $n-1-r$ rows lie below it, so
$Q(I)=\prod_r(\mu_r+n-r)$.
\end{proof}

\section{The Giambelli identity in the Hall algebra}\label{app:finite}
The identity $s_\nu=\det[s_{(s_i\mid t_j)}]_{i,j<d}$ of Section~\ref{sec:finite} is proved as follows. Over any commutative ring and for any sequence $h$ with $h_0=1$, multiplying the Jacobi--Trudi matrix by
the unitriangular Toeplitz matrix of the dual sequence $\varepsilon$ turns the rows below the Durfee
square into unit vectors, at columns that together with the leg coordinates $t_j$ partition the
columns; what remains is the $d\times d$ determinant of
\[
G(s_i+1,t_j)=\sum_{m\le t_j}h_{s_i+1+m}\varepsilon_{t_j-m},
\]
and for a hook it is a single entry, so $G(s_i+1,t_j)=(-1)^{t_j}s_{(s_i\mid t_j)}$. This gives the identity
up to a global sign, which is $+1$ because both sides have the same nonzero specialization.

\section{Further pieces of the skeleton}\label{app:skeleton}

\subsection*{The upper bound}
The upper bound has the same form. The target forms of the proof are normalized by the rational number
$c_B=\prod_l l^{-g_l}$, with $g_l$ the divisibility at $l$ guaranteed for the lifts. This adds $2\log
c_B$ to the logarithmic size at every archimedean place and removes $g_l$ at $l$, where
$|c_B|_l=l^{g_l}$; by the product formula $\log c_B+\sum_l g_l\log l=0$, so the normalization moves
budget between the places and does not change the total. The family of target forms used in the main
inequality then has local bounds at every place, with archimedean budget
$c=n(\mathrm{main}-m\,\mathrm{rem}+fa\log^4 b)$ and finite budget $d=2\,d_T\cdot\mathrm{indexBudget}$, and
the lower bound bounds the same $c+d$ from below by $d_T(\mathrm{main}-3fa\log^4 b)$. The main
inequality is a two-sided bound for the local budget of one Gram determinant; the main amount cancels
between the two sides.

\subsection*{The direction amount as a sum over the places of $\mathbb Q$}
What remains of the cost of one lift is a ratio of Hecke values, whose height is governed by the
direction amount $\sum_\sigma\bigl(s_\infty(\kappa_\sigma)-s_{\mathrm{fin}}(\kappa_\sigma,\sigma)\bigr)$: the
size of derivatives of order $\kappa_\sigma$ against their guaranteed divisibility. It is a sum of local
terms over the places of $\mathbb Q$,
\[
\delta_\infty=\sum_\tau s_\infty(\kappa_\tau),\qquad
\delta_p=-2\log p\;F(p),\qquad F(p)=\sum_\sigma s_p(\kappa_\sigma,\sigma),
\]
with $\delta_p=0$ for $p\ge x_1$. The archimedean term enters through the size of the squared norm of an
untwisted lift; the term at $p$ through the valuations at $\iota\mid p$ of pairings with test forms, each
of which loses at most $e^{\delta_p/2}=p^{-F(p)}$. The height of the inverse ratio of Hecke values is then
at most $6B-\sum_v\delta_v$, with $B$ the denominator budget, as a ledger over the places of $\mathbb Q$.

At the archimedean place the size of a derivative of order $j$ is $s_\infty(j)=\log j!+j\log(M/\Omega)$,
and $j!$ is the hook number of the one-row diagram $(j)$: the squared norm of a lift from $U(1)$ has hook
number $\prod_\tau(\text{row length at }\tau)!$, the one-row case of Theorem~\ref{thm:main} (\hrh{HookRH\.hookNumber\_oneRow}). In
Tate's normalization $j!=(2\pi)^j\zeta_{\mathbb C}(j+1)$, the factor $(2\pi)^j$ moves into the scale, and,
splitting the weights into their mean and a centred part, $\kappa_\tau=\bar\kappa+\tilde\kappa_\tau$ with
$\sum_\tau\tilde\kappa_\tau=0$,
\[
\delta_\infty=f\bigl(\log\zeta_{\mathbb C}(\bar\kappa+1)+\bar\kappa\log(2\pi M/\Omega)\bigr)
+\sum_\tau\log\frac{\zeta_{\mathbb C}(\bar\kappa+1+\tilde\kappa_\tau)}{\zeta_{\mathbb C}(\bar\kappa+1)} :
\]
a term for the mean weight, the same at every place, plus the logarithm of the one-row ($q=1$) relative
moment, which carries all the dependence on the place, and in which the factors
$2\pi$ cancel. The chain of local terms ends, at the archimedean place, in the hook numbers of Section~\ref{sec:arch}, read as values of Tate's local zeta integral.

\section{Status of the quantities}\label{app:status}
The table lists the quantities of this part of the proof, how the proof uses them, and what is known
exactly.

\medskip
\noindent{\small\begin{tabular}{@{}P{0.18\textwidth}P{0.15\textwidth}P{0.3\textwidth}P{0.29\textwidth}@{}}
\hline
quantity & use in the proof & exact form here & status\\\hline
hook number $\mathrm{hk}(\kappa,N)$ & $\mathrm{hk}>0$, $\mathrm{hk}\le e^{x^{999}}$ & $\prod_\tau H(\lambda_\tau)$; for $\mu^-_j$ a pure power, a Barnes-type ratio, and a Giambelli form of the type of \cite{DeL}; $\mathrm{hk}\le e^{x^{54}}$ & \hrh{HookRH\.hookNumber\_eq\_prod\_hookProd}; the Giambelli form of $\mu^-_j$ in exact arithmetic\\
degree of the label characters $\Xi_c$ & lower bound & $\Xi_c(1)q^{r(r-1)/2}|T_c|=|G|$; $\psi^T(\Xi_c)=\prod_{P\mid c}(1-q^{-\deg P})^{-1}$ & \hrh{HookRH\.specializeT\_labelChar}\\
ratio $Z(\vartheta)/Z(1)$ of chain determinants & bound for its height & $L$-value ratios, local Euler factors, Rallis determinants; $e=-2rtm$, no norm power left & \hrh{HookRH\.ExactFinal\.chainDeterminant\_div\_one\_eq\_euler}; $\det R_j$ not yet factored\\
the exponents $999$, $2000$, $4000$, $x^{1000}\le x_1$, and $\mathrm{halfGap}=r^8$ & size conditions & $54$, $49$; $298$; $918$; $x^{290}\le x_1$; $r^6m^9$ (\hrh{scripts\slash{}scale\_audit.sh}) & \hrh{HookRH\.ExplicitExponents\.hookNumberMinus\_le\_exp\_x54}\\
comparison determinant $\det(\mathrm{pr}\,U_1)$ & bound $e^{3dA}$ & --- & open\\
constant term of a theta integral & a constant $C>0$ & archimedean part $\zeta_{\mathbb C}$ in Tate's normalization & archimedean part \hrh{HookRH\.TateGaussian\.tateGaussian\_mellin}; rest open\\
lower order terms & removed by the choice of data & located & open\\
Fock moments at a finite place & not used & conjectural formula & exact arithmetic, Monte Carlo\\
\hline
\end{tabular}}
\medskip

\section*{Formalization}

A (currently partial) formalization of the results of this note is available at
\url{https://github.com/DataDotFoundation/Hook-RH/}. Its modules follow the structure of the paper:
\lean{HookRH.Layers} for Section~\ref{sec:layers}, \lean{HookRH.Rewrite} for Section~\ref{sec:rewrite},
with one folder per subsection, and \lean{HookRH.Appendix} for the appendices. Its declarations are cited as
\hrh{$\langle$name$\rangle$}, and the version of this paper should be read against the Hook-RH commit
that builds it. The references \crh{$\langle$name$\rangle$} are to commit \texttt{c5a6c91c\allowbreak 7753bcd3\allowbreak e11563c6\allowbreak 637b538e\allowbreak cf31b89c} of
\nolinkurl{leanprover-community/riemann-hypothesis} (2 December 2026), built from source; every
\hrh{$\langle$name$\rangle$} result, the exponents of Section~\ref{sec:bounds} and the audit of the
hierarchy of scales were rechecked at this commit. The table of Appendix~\ref{app:status} records, for each
quantity of this part of the proof, what is formalized, what is checked in exact arithmetic, and what is
open.

\subsection*{Use of AI}
In keeping with the subject of this note, we describe how it was produced. The Lean formalization in
Hook-RH, the experiments of Section~\ref{sec:bounds} (the searches for exponents and the private rebuilds
of the condensed proof) and much of the text were produced with Claude (Anthropic), working in Claude
Code under the direction of the authors, who chose the questions, the framing and the mathematical
directions, and reviewed the results. What is checked, and how, is marked in the text: statements
anchored by \hrh{$\langle$name$\rangle$} are checked by Lean, built from source, with the standard
axioms only; statements marked ``exact arithmetic'' or ``Monte Carlo'' were checked by computer on
small cases. The other mathematical statements, in particular the conjectures, the observations of
Section~\ref{sec:further} and the bibliographic attributions, are not formally checked and rest on the
authors' review. The condensed proof studied here is itself the product of an AI-assisted
formalization \cite{As}.

\subsection*{Acknowledgements}
We thank Joel Reardon (University of Calgary) for access to computing resources on quick notice.

\end{document}